\documentclass[11pt]{article}
\usepackage[letterpaper,margin=1in]{geometry}
\usepackage{amsmath,amssymb,amsthm,mathtools}
\usepackage{microtype}
\usepackage[hidelinks]{hyperref}
\usepackage[T1]{fontenc}

\AtBeginDocument{%
  \addtolength{\abovedisplayskip}{-6pt}%
  \addtolength{\belowdisplayskip}{-6pt}%
  \setlength{\belowdisplayshortskip}{4pt plus 1pt minus 1pt}%
}
\newtheorem{theorem}{Theorem}[section]
\newtheorem{lemma}[theorem]{Lemma}
\newtheorem{proposition}[theorem]{Proposition}
\newtheorem{corollary}[theorem]{Corollary}
\newcommand{\tr}{\operatorname{tr}}
\newcommand{\rank}{\operatorname{rank}}

\newcommand{\op}{\mathrm{op}}

\newcommand{\ones}{\mathbf 1}
\newcommand{\norm}[2]{\lVert#1\rVert_{#2}}
\allowdisplaybreaks[2]
\title{Spectral shift reduction and sharp stability for cuts and bisections}
\hypersetup{pdftitle={Spectral shift reduction and sharp stability for cuts and bisections},pdfauthor={Shufei Wu}}
\author{%
Shufei Wu\thanks{School of Mathematics and Information Science, Henan Polytechnic University, Jiaozuo, Henan 454003, China. E-mail: \href{mailto:shufeiwu@hotmail.com}{shufeiwu@hotmail.com}}}
\date{}
\begin{document}
\maketitle
\begin{abstract}
We prove that every graph $G$ of even order $n$ at edit distance $\Omega(n^2)$ from the class of disjoint unions of cliques has a bisection of size at least $e(G)/2+\Omega(n^{5/4})$. The exponent is best possible, as for unrestricted cuts. The balance constraint does, however, lower the threshold for a quadratic penalty. For a cut with sign vector $x$, consider its size minus $x^TRx/4$, where $R$ is positive semidefinite with diagonal entries at most a fixed $M$. For such graphs, the bound persists for cuts when $M<1/7$ and for bisections when $M<1/8$. Both thresholds are sharp and arise from the three-vertex path $P_3$.

Underlying these results is a general spectral shift reduction theorem. Suppose that $A+R+LI$ is positive semidefinite on the whole space or the zero-sum subspace, where $A$ is the adjacency matrix, $R\succeq0$ has diagonal entries at most $M$, and $1\le L=o(n^{1/4})$. After $o(n^2)$ edge edits, the graph becomes a clique blow-up of an induced subgraph. On this subgraph, the shift can be reduced to one by adding only $o(1)I$ to the restriction of the original $R$. We also prove a quantitative separation between penalized cuts and bisections for $1/8\le M<1/7$ and establish rigidity of both the graph and the penalty matrix at $M=1/8$.
\end{abstract}

\medskip
\noindent\textbf{Keywords:} spectral stability, maximum cuts, maximum bisections, positive semidefinite corrections, clique blow-ups.

\medskip
\noindent\textbf{MSC 2020:} Primary 05C50; Secondary 05C75, 05C35.

\section{Introduction}
A cut of a graph $G$ is a bipartition of its vertex set, and its size is the number of edges between the two parts. Every graph has a cut of size at least $e(G)/2$, where $e(G)=|E(G)|$. The \emph{surplus} of a cut is its size minus $e(G)/2$. A fundamental problem is to understand how the structure of $G$ determines its maximum cut surplus. Yip~\cite{Yip} proved that every $n$-vertex graph $G$ at edit distance $\Omega(n^2)$ (measured by edge additions and deletions) from a disjoint union of cliques has a cut of size at least $e(G)/2+\Omega(n^{5/4})$. Does the same bound hold for bisections, that is, cuts with two equally sized parts?

This balance requirement is substantial: in dense graphs,
the maximum cut surplus can be $\Theta(n^{3/2})$,
whereas the maximum bisection surplus can be only
$\Theta(n)$ (Section~\ref{sec:bis}).
 Nevertheless, we prove that the sharp $n^{5/4}$ lower bound survives. More precisely, for every fixed $\tau>0$, every sufficiently
large even-order graph requiring at least $\tau n^2$
edge additions or deletions to become a disjoint union
of cliques has a bisection of size at least
$e(G)/2+c_\tau n^{5/4}$ for some $c_\tau>0$.

\subsection{Sharp stability for cuts and bisections}

One way to encourage balance is to subtract $t(|S|-|T|)^2/4$ from the surplus of a cut $(S,T)$, where $t\ge0$. This leaves every bisection unchanged. With $x$ the sign vector of $(S,T)$ and $J$ the all-ones matrix, this penalty is $x^T(tJ)x/4$.
For a vertex weighting $u$, the difference between the total weights of the two sides is $u^Tx$. A quarter of the sum of these squared differences over several weightings takes the form $x^TRx/4$. Here $R$ is positive semidefinite (PSD), and every PSD matrix arises in this way. The penalty $x^TRx/4$ can now affect even a bisection. How large can the diagonal entries of $R$ be before the $n^{5/4}$ bound fails?

Write $A=A_G$ for the adjacency matrix of $G$. Since each edge contributes $2$ to $x^TAx$ if its ends lie on the same side and $-2$ otherwise, the penalized surplus is $-x^T(A+R)x/4$. A bisection imposes the single additional condition $\ones^Tx=0$, where $\ones$ is the all-ones vector. We assume that $n$ is even whenever we consider bisections. For cuts ($\star=\mathrm f$) and bisections ($\star=\perp$), respectively, put
\[
 \mathcal S_{\mathrm f}=\{-1,1\}^n,\qquad
 \mathcal S_\perp=\{x\in\{-1,1\}^n:\ones^Tx=0\},\qquad
 s_\star(G,R)=\frac14\max_{x\in\mathcal S_\star}-x^T(A+R)x.
\]
The penalized surplus need not be nonnegative. We call a disjoint union of cliques a \emph{cluster graph} and write $d_{\rm cl}(G)$ for the minimum number of edge edits needed to turn $G$ into a cluster graph.

\begin{theorem}\label{thm:bis}
Put $m_{\mathrm f}=1/7$ and $m_\perp=1/8$. Fix a model and $0\le M<m_\star$. Let $G$ be an $n$-vertex graph. For every PSD matrix $R$ with $R_{ii}\le M$, the following hold for sufficiently large $n$ (depending on the fixed parameters in each assertion).
\begin{enumerate}
\renewcommand{\labelenumi}{(\roman{enumi})}
\item For each fixed $\tau>0$, if $d_{\rm cl}(G)\ge\tau n^2$, then $s_\star(G,R)\ge c_{M,\tau}n^{5/4}$ for some $c_{M,\tau}>0$.
\item For each fixed $\xi>0$, if $s_\star(G,R)\le n^{5/4-\xi}$, then $d_{\rm cl}(G)=O_{M,\xi}(n^{2-\eta})$ for some $\eta>0$.
\end{enumerate}
The exponent $5/4$ is best possible already for $R=0$. On the other hand, for every $M\ge m_\star$ there are arbitrarily large graphs with $d_{\rm cl}(G)=n^2/9$ and a rank-one PSD matrix of diagonal at most $M$ for which $s_\star(G,R)=n/4$.
\end{theorem}

For the unpenalized maximum-cut case, Janzer, Tomon and Yip~\cite{JTY} proved an $n^{5/4-o(1)}$ lower bound for graphs at edit distance $\Omega(n^2)$ from a disjoint union of cliques; Yip~\cite{Yip} sharpened this to $\Omega(n^{5/4})$. Balance leaves the exponent unchanged, but it lowers the threshold for the penalty. Both constants can be seen on the three-vertex path $P_3$.

A graph is a cluster graph precisely when it contains no induced $P_3$. On a cluster graph, $A+I$ is positive semidefinite, since each diagonal block corresponding to a component is an all-ones matrix. How large a diagonal bound is needed to make $A_{P_3}+I+R$ positive semidefinite, either on the whole space or just on the zero-sum subspace? With the centre listed first, put
\[
B=I_3+A_{P_3},\qquad
x(a)=\left(a,-\tfrac{1-a}{2},-\tfrac{1-a}{2}\right)^T,
\qquad 0\le a\le1.
\]
Then $\norm{x(a)}{1}=1$ and
\[
-x(a)^TBx(a)=\frac17-\frac72\left(a-\frac37\right)^2.
\]
The maximum is $1/7$, attained at $a=3/7$. The zero-sum constraint $\ones^Tx(a)=2a-1=0$ forces $a=1/2$, giving $1/8$. For a PSD matrix $R$ with diagonal at most $M$, we have $|R_{ij}|\le\sqrt{R_{ii}R_{jj}}\le M$. Hence $x^TRx\le M\norm{x}{1}^2$, and positivity of $B+R$ on the chosen space therefore forces $M\ge1/7$ on the whole space and $M\ge1/8$ on $\ones^\perp$. Rank-one matrices attain both values (Section~\ref{sec:thresholds}).

\subsection{Spectral shift reduction}

Why does this three-vertex calculation determine a bound for cuts in an arbitrary graph? The difficulty is that a small surplus controls the quadratic form of $A+R$ only on sign vectors. Even after passing to real vectors, the shift needed to make the form positive semidefinite may be much larger than one.

Fix $M$ and $c>0$. If the penalized surplus is at most a sufficiently small multiple of $n^{5/4}$ and $n$ is large, we can discard an arbitrarily small fixed fraction of the vertices to obtain
\[
 A+R+LI\succeq 0,\qquad L\le c n^{1/4},
\]
for the restricted matrices, with the inequality required only on $\ones^\perp$ for bisections. This step combines a reduction based on Janzer, Tomon and Yip~\cite{JTY} with a rounding argument (Section~\ref{sec:bis}). We then need to reduce the shift to one by editing few edges.

To see why the shift $1$ is special, first take $R=0$. In this case $A+I\succeq0$ characterizes cluster graphs. The study of graphs with bounded least eigenvalue goes back to Hoffman~\cite{Hoffman}; see also~\cite{KCY}. Yip~\cite{Yip} proved that for every fixed $0<\gamma<1/4$, a graph with $\lambda_{\min}(A)\ge -n^\gamma$ can be made into a cluster graph by $O(n^{2-\delta})$ edge edits for some $\delta>0$. The exponent $1/4$ is sharp. In other words, if $A+LI\succeq0$ with $1\le L\le n^\gamma$, these edits reduce the shift to $1$.

A bounded diagonal alone does not prevent a PSD correction from cancelling a negative eigenvalue of order $n$. For example, for $K_{m,m}$, the vector $s=(\ones_m,-\ones_m)^T$ gives $A+ss^T/2=J/2\succeq0$, although the least eigenvalue of $A$ is $-m$ and the graph is \emph{quadratically far} (at edit distance $\Omega(n^2)$) from cluster graphs. Xu and Zhou~\cite{XZ} obtain structural recovery under a small-negative-eigenvalue condition with an additional Frobenius-norm bound on the correction.

Can we still reduce the shift to one while keeping the prescribed correction? Our answer is that, after a small number of edits, the graph can be reconstructed from an induced subgraph by replacing each of its vertices by a clique. On this set of representatives we reduce the shift to $1$, adding only a vanishing amount to the diagonal of the original correction. This works in both spaces whenever $1\le L=o(n^{1/4})$.

All graphs are finite, simple and undirected, with at least one vertex unless otherwise stated. Write $B[X]$ for the principal submatrix of $B$ indexed by $X$, and $d_{\rm edit}(G,H)=|E(G)\triangle E(H)|$ for graphs on the same vertex set.

We now view the penalty matrix $R$ as a way to repair $A+LI$ on either the whole space or $\ones^\perp$. A \emph{feasible repair} of a real symmetric matrix $C$ is a PSD matrix $R$ such that $C+R$ is positive semidefinite on the chosen space. For $G$ at shift $L\ge1$ we take $C=A+LI$. The \emph{repair budget} is the minimum of $\max_v R_{vv}$ over all such repairs, with no further restriction on rank or Frobenius norm. We denote it by $\rho(A,L)$ in the \emph{full-space model} and by $\rho_\perp(A,L)$ in the \emph{zero-sum model}, writing $\rho_\star$ for either budget ($\star=\mathrm f$ or $\perp$, respectively).

A \emph{clique blow-up} of $F$ replaces each vertex by a nonempty clique. Two distinct cliques are completely joined if the corresponding vertices are adjacent in $F$, and there are no edges between them otherwise. At unit shift this operation preserves the repair budget in both models (Section~\ref{sec:representatives}).

Our next theorem gives polynomial error bounds when $L$ lies a fixed power below $n^{1/4}$. Crucially, the repair on the representatives $X$ has the form $R[X]+\lambda I_X$ for the very matrix $R$ we started with.

\begin{theorem}\label{thm:main}
Fix $M\ge0$ and $0\le\gamma<1/4$. There exist $C,\eta>0$, depending only on $M$ and $\gamma$, such that the following holds. Let $G$ be a graph of order $n$, let $1\le L\le n^\gamma$, and let $R$ be a feasible repair at shift $L$ in either model, with $R_{vv}\le M$ for every $v\in V(G)$.

Then there exist a nonempty set $X\subseteq V(G)$, a map $\pi:V(G)\to X$ with $\pi(x)=x$ for every $x\in X$, and $0\le\lambda\le Cn^{-\eta}$ such that the clique blow-up $H$ of $G[X]$ with parts $\pi^{-1}(x)$ satisfies
\[
d_{\rm edit}(G,H)\le Cn^{2-\eta}.
\]
Moreover, the matrix defined by
\[
(R_H)_{uv}=R_{\pi(u),\pi(v)}+\lambda\mathbf1_{\{\pi(u)=\pi(v)\}}
\]
is a feasible repair of $H$ at unit shift in the same model. In particular,
\[
\rho_\star(A_H,1)=\rho_\star(A_{G[X]},1)\le M+Cn^{-\eta}.
\]
\end{theorem}

Theorem~\ref{thm:main} is the general reduction underlying the structural results that follow: it lowers the spectral shift while retaining the prescribed correction on the representatives. The cut and bisection theorems show what this reduction yields at the sharp local thresholds, while the separation and rigidity results describe the structure at and between those thresholds.

We call $X$ the \emph{representative set} and $\pi$ the \emph{retraction} onto $X$.

The polynomial form gives quantitative stability, while the fixed-accuracy form reaches the scale needed for the sharp $n^{5/4}$ surplus bound. Theorem~\ref{thm:fixed} gives the same construction for each fixed $0<\epsilon\le1$ and all sufficiently large $n$ whenever $1\le L\le c_{M,\epsilon}n^{1/4}$. It bounds the edit cost by $\epsilon n^2$, the increment by $\epsilon$, and the number of representatives independently of $n$. In particular, both normalized errors vanish whenever $L=o(n^{1/4})$. The scale is sharp even with zero initial repair and any fixed target budget at unit shift (Theorem~\ref{thm:sharp}).

To see how this gives the two thresholds, suppose $M<m_\star$ and take $0<\epsilon<m_\star-M$. An induced $P_3$ in the recovered graph would inherit a unit-shift repair of diagonal at most $M+\epsilon<m_\star$, contradicting the path test. Thus the recovered graph is a cluster graph. Taking the discarded fraction and $\epsilon$ sufficiently small in terms of $\tau$ proves the first assertion of Theorem~\ref{thm:bis} by contraposition. The polynomial error estimate gives the second assertion via Proposition~\ref{prop:brec}. Section~\ref{sec:thresholds} gives the corresponding spectral criterion (Corollary~\ref{cor:cluster}) and treats general induced obstructions.

\subsection{Separation and rigidity}

The two thresholds leave a range in which bisection stability can fail while cut stability still holds. How different can the two surpluses be in this range? Write $\operatorname{sp}_R(G)=s_{\mathrm f}(G,R)$ and $b_R(G)=s_\perp(G,R)$ for the penalized maximum-cut and maximum-bisection surpluses, respectively. For every fixed $1/8\le M<1/7$, the equal-part blow-up of $P_3$ gives even-order examples with $d_{\rm cl}(G)=n^2/9$ and a rank-one penalty $R$ of diagonal $M$ for which
\[
 \operatorname{sp}_R(G)=\Theta_M(n^2),\qquad b_R(G)=n/4.
\]
See Proposition~\ref{prop:separation}.

The separation in this example is forced whenever the bisection surplus is small and the graph is quadratically far from cluster graphs. At the first threshold we can even recover the original penalty matrix. We write $\norm{\cdot}{F}$ for the Frobenius norm.

\begin{theorem}\label{thm:rigidity}
Fix $1/8\le M<1/7$. Let $G$ range over graphs with given PSD penalties $R$ of diagonal at most $M$ such that $b_R(G)=o(n^{5/4})$ and $d_{\rm cl}(G)=\Omega(n^2)$. Then, for the same penalty,
\[\operatorname{sp}_R(G)=\Theta(n^2).\]
If $M=1/8$, there is a graph $H$ on the same vertex set with $d_{\rm edit}(G,H)=o(n^2)$ and $\rho_\perp(A_H,1)\le1/8$. It has exactly one nonclique component, a clique blow-up of $P_3$ with three parts of order $\Omega(n)$, and
\[\norm{R-ww^T/8}{F}=o(n),\]
where $w$ equals $-1$ on its two end parts and $+1$ everywhere else.
\end{theorem}

The separation holds even for unrelated penalties. For fixed $\tau>0$, $M\ge0$ and $0\le M'<1/7$, suppose $d_{\rm cl}(G)\ge\tau n^2$ and $b_R(G)\le c n^{5/4}$ for some PSD penalty of diagonal at most $M$. For sufficiently small $c>0$ and sufficiently large $n$, every PSD penalty $S$ of diagonal at most $M'$ then satisfies $\operatorname{sp}_S(G)=\Omega_{M,M',\tau}(n^2)$ (Theorem~\ref{thm:uniform-separation}).

A further structural question is what replaces cluster graphs above the path thresholds. For fixed $M<1/6$, Theorem~\ref{thm:next} gives a graph within $o(n^2)$ edits whose components are cliques or clique blow-ups of $P_3$ and whose unit-shift budget is at most $M$. This holds if $\rho_\star(A,L)\le M$ for some $1\le L=o(n^{1/4})$, or if $s_\star(G,R)=o(n^{5/4})$ for a PSD penalty of diagonal at most $M$. At $M=1/6$, clique blow-ups of $P_4$ obstruct this classification in both models. For $m_\star\le M<1/6$ the largest possible distance from cluster graphs under these hypotheses is $n^2/9+o(n^2)$. Near equality forces an almost balanced clique blow-up of $P_3$ up to $o(n^2)$ edits (see also Corollary~\ref{cor:balancedpath}).

Recent work has related spectral information to cut surplus~\cite{JMTZ} and positive discrepancy~\cite{RST}. The bisection-width result of Janzer, Tomon and Yip~\cite{JTY} concerns the minimum bisection of regular graphs in a prescribed degree range; here we study the maximum bisection with a PSD penalty on arbitrary graphs. The balance constraint requires a separate rounding argument, as in Section~\ref{sec:bis}. Combining our polynomial recovery with the induced-path estimates of Xu and Zhou~\cite{XZ} gives a spectral characterization at arbitrary fixed budgets (Corollary~\ref{cor:dichotomy}).

\paragraph{Proof overview.}
The central difficulty is to recover the underlying graph structure while retaining the prescribed positive semidefinite correction. In particular, the diagonal of a spectral approximation must be controlled: an error of one at every diagonal entry contributes only $n$ to the squared Frobenius norm, yet a positive error of this size on the representatives could cost us an entire unit of shift.

We first work at fixed accuracy. A Schur-product lift lets us adapt Yip's spectral recursion~\cite{Yip} to the repaired matrix. We truncate on the original space and group vertices with similar adjacency rows. A variance estimate rules out large positive diagonal errors at all but a small fraction of the vertices. We can then choose representatives $X$ for which $R[X]+\lambda I_X$ suffices, with $\lambda$ small.

The variance argument uses a finite cover whose size depends on the accuracy. To obtain polynomial bounds we instead find large induced subgraphs that are nearly complete or nearly empty. We combine the densification methods of Jin, Milojevi\'c, Tomon and Zhang~\cite{JMTZ} and Yip~\cite{Yip} with a descent in the repair budget. The cheaper local repairs help us find these subgraphs. We use the subgraphs to control the diagonal while keeping the prescribed repair for recovery.

\section{Schur lifting and spectral approximation}\label{sec:lift}
To reconstruct the graph from a small set of representatives, we first seek a low-rank approximation to its adjacency matrix. We control the spectral tail of the repaired form at a prescribed rank. The same estimates give a nuclear-norm approximation of the adjacency matrix with controlled Frobenius error.

\subsection{Repairs and matrix notation}\label{sec:matrix}
The dimensions of $I,J$ and $\ones$ will be clear from the context. We write $\ones_S$ for the indicator of $S$ in the ambient vertex set and identify an adjacency matrix $B$ with its graph when writing $e(B)$ and $\Delta(B)$. For a matrix of order $n$ put $Q=I-J/n$, the orthogonal projection onto $\ones^\perp$. We use subscripts to specify dimensions when needed.

A symmetric matrix $C$ is positive semidefinite on $\ones^\perp$ if and only if $QCQ\succeq0$. In either model a repair restricts to every principal submatrix, since extending a test vector by zeros preserves its coordinate sum. Both repair budgets are attained. Indeed, a sufficiently large scalar multiple of $I$ is feasible, and the feasible repairs with diagonal bounded by this scalar form a compact set.

Every PSD matrix $R$ is a Gram matrix $R_{ij}=\langle r_i,r_j\rangle$ of real vectors, and conversely. A bound $R_{ii}\le M$ means that $\norm{r_i}{2}^2\le M$. For a cut $(S,T)$ with sign vector $x$, its penalty therefore measures the imbalance between two vector sums:
\[
 \tfrac14 x^TRx=\tfrac14\left\|\sum_{i\in S}r_i-\sum_{i\in T}r_i\right\|^2.
\]
Under this diagonal bound, for any real vector $y$ we similarly have $y^TRy=\|\sum_i y_i r_i\|^2\le M\norm{y}{1}^2$.

Constants may depend on fixed parameters; subscripts on asymptotic notation emphasize the permitted dependence. For symmetric matrices, $B\preceq C$ means $C-B\succeq0$ (the \emph{Loewner order}). Write $a_+=\max\{a,0\}$ and $\langle B,C\rangle_F=\tr(B^TC)$ for the Frobenius inner product.

Write $\norm{\cdot}{*}$ and $\norm{\cdot}{\op}$ for the nuclear (trace) and operator (spectral) norms, respectively.

\subsection{Schur lifting and spectral estimates}
For the spectral approximation lemmas we work with a full-space witness
\begin{equation}\label{eq:repair}
 A+R+LI\succeq0,\qquad R\succeq0,\qquad R_{ii}\le M,\qquad L\ge1.
\end{equation}
The next lemma supplies an auxiliary full-space repair when we start in the zero-sum model. We use it for estimates only. In Section~\ref{sec:fixed} we return to the prescribed repair on the original space.

\begin{lemma}\label{lem:conditional}
Let $B$ be an adjacency matrix of order $m$, $\sigma\in\{-1,1\}$, and $1\le L\le m$. Suppose $R\succeq0$, $R_{ii}\le M$ and $Q(\sigma B+R+LI)Q\succeq0$. Put $C=\sigma B+R+LI$, $u=C\ones/m-(\ones^TC\ones)/(2m^2)\ones$, and $w=u+\ones$. Then
\[\sigma B+\widehat R+LI=QCQ+ww^T\succeq0,\qquad \widehat R=R+uu^T+J\succeq0,\]
with $\widehat R_{ii}\le\widehat M=M+1+9(2+M)^2/4$ and $\norm{w}{\infty}=O_M(1)$.
\end{lemma}
\begin{proof}
Expand $C=QCQ+u\ones^T+\ones u^T$. Since $|R_{ij}|\le M$ and $L\le m$, both the row means of $C$ and its overall mean have absolute value at most $2+M$. Hence $|u_i|\le3(2+M)/2$, proving the claims.
\end{proof}

Convex minimization gives an auxiliary repair with controlled diagonal and Frobenius norm. The prescribed repair remains unchanged.
\begin{lemma}\label{lem:energy}
Let $C$ be any real symmetric $m$-by-$m$ matrix admitting $S\succeq0$ with $C+S\succeq0$ and $S_{ii}\le M$. There exists a feasible $R$ with $R_{ii}\le2M$ and
\[\norm{R}{F}^2\le2\norm{C}{F}^2+2m\max_i(C^2)_{ii}.\]
\end{lemma}
\begin{proof}
Minimize $\Phi(S)=\tr S+m\max_i S_{ii}$ over all $S\succeq0$ with $C+S\succeq0$. The original feasible witness has objective at most $2Mm$, and the corresponding sublevel set is compact since the trace bounds the norm of a PSD matrix. A minimizer $S$ has diagonal at most $2M$. Put $K=C+S$ and take $\lambda\ge\max(1,\norm{S}{\op},\norm{K}{\op})$. By functional calculus $K^2\preceq\lambda K$, $S^2\preceq\lambda S$, and
\[K^2-S^2/2+C^2=(S+2C)^2/2\succeq0.\]
Therefore $T=S-S^2/(2\lambda)+C^2/\lambda$ satisfies $T\succeq S/2\succeq0$ and $C+T\succeq0$. The feasible set of the minimization has no hard diagonal constraint. By minimality,
\[0\le\Phi(T)-\Phi(S)\le -\frac{\norm{S}{F}^2}{2\lambda}+\frac{\norm{C}{F}^2+m\max_i(C^2)_{ii}}{\lambda}.\]
Taking $R=S$ proves the lemma.
\end{proof}

Write $\circ$ for entrywise multiplication (the \emph{Schur product}) and $X^{\circ h}$ for the $h$th Schur power, with $X^{\circ0}=J$. For $R=0$, the identity $A^{\circ2}=A$ gives $(A+LI)^{\circ2}\preceq A+LI+L^2I$. To handle a general repair, we add $J$ to collect the terms involving $A$ and $A\circ R$ into Schur products with $K=A+J+R+LI$. As we verify below,
\[
 K^{\circ2}\preceq 3K+2K\circ R+L^2I.
\]
To absorb $K\circ R$ as well, we seek a multiplier $W\succeq J$ such that $W^{\circ2}$ and $R\circ W$ are each dominated by a constant multiple of $W$. Then $K\circ W$ dominates $K$ and, after rescaling, satisfies the Schur-square inequality needed for the spectral recursion. For a series in Schur powers of a rescaled $R$, squaring convolves the coefficients and multiplication by $R$ shifts them. The coefficients $(h+1)^{-2}$ admit both bounds.

\begin{lemma}\label{lem:lift}
Under \eqref{eq:repair}, let $m_0=\max(1,M)$, $Z=R/(4m_0)$, $K=A+J+R+LI$, and
\[ W=\sum_{h\ge0}\frac{Z^{\circ h}}{(h+1)^2},\qquad B=K\circ W.\]
There is a constant $a_M>0$ such that $P=B/a_M$ satisfies
\begin{equation}\label{eq:schur}
 P\succeq0,\quad P^{\circ2}\preceq P+L^2I,\quad \tr P\le nL,
 \quad\norm{P}{F}^2=O_M(n^2+nL^2).
\end{equation}
Moreover, $0\preceq K\preceq a_MP$.
\end{lemma}
\begin{proof}
The matrices $K,Z,W,B$ are positive semidefinite, $K\succeq J$, and $|Z_{ij}|\le1/4$. All series converge in finite-dimensional matrix norms. Booleanity and the zero diagonal of $A$ give
\[
K^{\circ2}=K\circ(3J+2R)-2J-3R-R^{\circ2}+(L^2-L)I.
\]
Splitting the coefficient convolution at $h/2$ bounds it by
\[\sum_{j=0}^h\frac{1}{(j+1)^2(h-j+1)^2}\le\frac{8}{(h+1)^2}\sum_{j\ge0}\frac1{(j+1)^2}<\frac{16}{(h+1)^2}.\]
The Schur product theorem~\cite{Schur} gives $W^{\circ2}\preceq16W$ and $Z\circ W\preceq4W$ (the latter by shifting coefficients). Also $W_{ii}\le4/3$. Taking the Schur product of the displayed identity with $W^{\circ2}$ and dropping the negative semidefinite terms yields
\begin{align*}
B^{\circ2}&\preceq48B+32K\circ R\circ W+2L^2I\\
&\preceq(48+512m_0)B+2L^2I,
\end{align*}
where we used $R=4m_0 Z$ and $Z\circ W\preceq4W$.
Choose $a_M$ sufficiently large. The trace bound follows from $L\ge1$; the off-diagonal entries are bounded and the diagonal entries are $O_M(L)$, giving \eqref{eq:schur}. In particular $\norm{P}{F}=O_M(n)$ for $L\le\sqrt n$, as used below.

Since $W-J\succeq0$, the Schur product theorem also gives $a_MP-K=K\circ(W-J)\succeq0$.
\end{proof}

For a positive semidefinite matrix $B$, denote by $B_r=\sum_{i=1}^r\lambda_i(B)v_iv_i^T$ its rank-at-most-$r$ \emph{spectral truncation}, where $\lambda_1(B)\ge\cdots\ge\lambda_m(B)$ are the eigenvalues of the matrix of order $m$ and $v_i$ are corresponding orthonormal eigenvectors (ties may be broken arbitrarily). We put $B_0=0$. If $0\preceq B\preceq a_MP$, then the min--max principle gives $\lambda_i(B)\le a_M\lambda_i(P)$ for eigenvalues in decreasing order. For $t>0$ put $S_t(P)=\sum_{\lambda_i(P)\ge t}\lambda_i(P)$. Taking $r=\#\{i:\lambda_i(P)\ge t\}$ gives
\begin{equation}\label{eq:rankcomparison}
 \norm{B_r}{*}\le a_MS_t(P),\qquad
 \norm{B-B_r}{F}^2\le a_M^2\sum_{\lambda_i(P)<t}\lambda_i(P)^2,
\end{equation}
No common eigenbasis is required.

\begin{lemma}\label{lem:recursive}
Suppose $P$ satisfies \eqref{eq:schur}. For an integer $k\ge2$ with $n/L^2\ge16^k$, put $T_k=8n^{1-1/k}L^{2/k}$. Writing $S_t=\sum_{\lambda_i(P)\ge t}\lambda_i(P)$, we have $S_{T_k}\le4nL^{1/k}$.
\end{lemma}
\begin{proof}
We adapt the proof of Yip's Proposition~1.11~\cite{Yip} to the lifted matrix $P$. The recursion uses only $P\succeq0$ and $P^{\circ2}\preceq P+L^2I$. The trace bound enters in the final step. Put $D_*=L^2$. Let $P'$ be the truncation of $P$ at $T_k$, with rank $N$ and diagonal $a_i$. If $N=0$ there is nothing to prove. We construct $0\preceq M_j\preceq P$ with rank at most $N^j$ and
\[c_j:=\sum_i\bigl(a_i-(M_j)_{ii}^{1/j}\bigr)_+\le2n^{1-1/j}D_*^{1/j}N\qquad(1\le j\le k).\]
Start with $M_1=P'$. For $j\ge2$ set $j_1=\lfloor j/2\rfloor$, $j_2=\lceil j/2\rceil$ and $M'=M_{j_1}\circ M_{j_2}\preceq P+D_*I$. Set
\[U=P^{1/2}(P+D_*I)^{-1/2},\quad M_j=UM'U,\quad E=(I-U)M'(I-U).\]
Both ranks are at most $N^j$; $M_j\preceq P$ and, by functional calculus, $E\preceq (\sqrt{P+D_*I}-\sqrt P)^2\preceq D_*I$. This is valid also when $P$ is singular. The row-norm triangle inequality for a square root of $M'$, followed by subadditivity of the power $2/j$, yields
\[(M'_{ii})^{1/j}\le (M_j)_{ii}^{1/j}+E_{ii}^{1/j}.\]
The weighted geometric mean of the preceding two diagonal roots is at least their minimum, so it is at least $a_i$ minus the sum of the two preceding deficits. Hence
\[c_j\le c_{j_1}+c_{j_2}+n^{1-1/j}D_*^{1/j}N,\]
where the final term follows from $\tr E\le D_*N^j$ and the power mean inequality. The first two terms together are at most
\[4n^{1-1/j_2}D_*^{1/j_2}N\le n^{1-1/j}D_*^{1/j}N,\]
since $jj_2/j_1\le2k$ and $n/D_*\ge16^k$. This closes the induction. Since $c_k\le T_kN/4\le S_{T_k}/4$, the sum of the $k$th roots of the diagonal entries of $M_k$ is at least $S_{T_k}/2$. The power mean inequality now gives
\[nL\ge\tr P\ge\tr M_k\ge n^{1-k}(S_{T_k}/2)^k.\]
In fact $S_{T_k}\le2nL^{1/k}$, which implies the asserted bound.
\end{proof}

For later use, suppose $1\le L\le n^{1/4}$. For $T_2\le t\le n/2$, set
\[k=\lfloor\log(n/L^2)/\log(8n/t)\rfloor.\]
Then $k\ge2$, $T_k\le t$ and $n/L^2\ge16^k$. Since $\log L\le\tfrac12\log(n/L^2)$ and $1/k\le\tfrac32\log(8n/t)/\log(n/L^2)$, Lemma~\ref{lem:recursive} gives $S_t(P)\le4n(8n/t)^{3/4}$. Below $T_2$ use $S_t(P)\le nL$. Consequently, for $0<a\le1/2$,
\begin{equation}\label{eq:coarse-tail}
 \int_0^{an}S_t(P)\,dt\le 8n^{3/2}L^2+C a^{1/4}n^2.
\end{equation}

\begin{lemma}\label{lem:approx}
Fix $0<g<1/4$ and $M\ge0$. Under \eqref{eq:repair} with $L\le n^g$, one may choose $q<1$ arbitrarily close to $g/(1-3g)$ from above. For each fixed $a>0$, there are constants $b_0>0$ and $C$ such that, for all sufficiently large $n$ and every $n^{-b_0}\le z\le1$, there is a symmetric matrix $H$ satisfying
\begin{equation}\label{eq:approx}
 \norm{A-H}{F}^2\le an^2z,\qquad \norm{H}{*}\le Cnz^{-q}.
\end{equation}
\end{lemma}
\begin{proof}
Fix the desired exponent by choosing an integer $j_0\ge2$ so that $c=(1+1/j_0)g/(1-2g)<1/2$, and put $q=c/(1-c)$. For $T_{j_0}\le t\le n/2$, set $j=\lfloor\log(n/L^2)/\log(8n/t)\rfloor$. Then $j\ge j_0$, $T_j\le t<T_{j+1}$ and $n/L^2\ge16^j$. Lemma~\ref{lem:recursive} gives $S_t\le C n(t/n)^{-c}$, using $1/j\le(1+1/j_0)\log(8n/t)/\log(n/L^2)$ and $\log L\le g\log(n/L^2)/(1-2g)$. For $T_{j_0}\le t\le n/2$, integrate using~\eqref{eq:coarse-tail} on $[0,T_{j_0}]$ and the bound with exponent $c$ on $[T_{j_0},t]$. Since the integral over $[0,t]$ equals $\sum_i\lambda_i\min(t,\lambda_i)$, this gives
\[\sum_{\lambda_i(P)<t}\lambda_i(P)^2\le Cn^{2-\kappa}+Cn^2(t/n)^{1-c},\]
where $\kappa=\min\{1/2-2g,(1-2g)/(4j_0)\}>0$. Indeed, the initial integral is at most $8n^{3/2}L^2+Cn^2(T_{j_0}/n)^{1/4}$.

We now choose the cutoff to achieve the prescribed tolerance $a$. Set $t=bnz^{1/(1-c)}$ with a fixed $0<b\le1/2$ sufficiently small that the error in \eqref{eq:rankcomparison} from the second term is at most $an^2z/2$. Choose
\[0<b_0<\min\{\kappa,1-2g,(1-c)(1-2g)/j_0\}.\]
Uniformly for $z\ge n^{-b_0}$, $t/T_{j_0}\ge(b/8)n^{(1-2g)/j_0-b_0/(1-c)}\to\infty$, and both $n^{2-\kappa}$ and $nL^2$ are $o(n^2z)$. Take $r=\#\{i:\lambda_i(P)\ge t\}$ and $H=K_r-R-J$. Since $K-K_r\succeq0$, the error $A-H=K-K_r-LI$ has squared Frobenius norm at most $\norm{K-K_r}{F}^2+nL^2$. Equation~\eqref{eq:rankcomparison} gives the first bound of \eqref{eq:approx}, after increasing one uniform lower bound on $n$. For the second, $\norm{H}{*}\le a_MS_t(P)+(M+1)n$. Finally $q$ approaches $g/(1-3g)$ as $j_0$ increases.
\end{proof}

\section{Spectral truncation and representative recovery}\label{sec:fixed}
Throughout this section $R$ is a feasible repair in the chosen model with diagonal at most a fixed $M$. In both models we truncate the positive semidefinite form on its original space. The remaining task is to control exceptional diagonal entries, first at fixed accuracy and later at polynomial accuracy.

\subsection{Truncation on the original space}
The lift controls the spectrum, but its auxiliary repair may have a larger diagonal. To retain $R$, we decompose $A+LI$ into the positive semidefinite form on the chosen space, the terms removed by projection, and $-R$. We truncate only the first term.

Let $C=A+R+LI$, let $\Pi=I$ in the full-space model and $\Pi=Q$ in the zero-sum model, and put
\[
 B=\Pi C\Pi,\qquad F=C-B,\qquad D=B_r+F-R.
\]
Here $1\le r\le n$ and $1\le L\le n^{1/4}$. In the full-space case $F=0$; in the zero-sum case Lemma~\ref{lem:conditional} gives $F=u\ones^T+\ones u^T$ with $\norm{u}{\infty}=O_M(1)$. Use the full-space repair $\widehat R$ from that lemma when forming the Schur lift, or $\widehat R=R$ in the full-space case. In either case $0\preceq B\preceq K\preceq a_{\widehat M}P$. In particular,
\begin{equation}\label{eq:unified-order}
 \Pi(D+R)\Pi=B_r\succeq0,\qquad A+LI-D=B-B_r\succeq0.
\end{equation}
The second inequality holds on the full space in both models.

We record a bound for truncation at a specified rank. By~\eqref{eq:coarse-tail}, for $0<a\le1/2$,
\[
 \sum_{\lambda_i(P)<an}\lambda_i(P)^2\le\int_0^{an}S_t(P)\,dt
 \le 8n^{3/2}L^2+C a^{1/4}n^2.
\]
Since $\norm{P}{F}\le C_M n$, taking $a=C'_M/\sqrt r$ with $C'_M>C_M$ leaves at most $r$ eigenvalues of $P$ at least $an$. Using \eqref{eq:rankcomparison}, and enlarging the constant for the bounded values of $r$ for which $a>1/2$, we obtain
\begin{equation}\label{eq:unified-tail}
 n^{-2}\norm{B-B_r}{F}^2\le C_M\left(\frac{L^2}{\sqrt n}+r^{-1/8}\right).
\end{equation}
The same bound, with a changed constant, holds for $n^{-2}\norm{A-D}{F}^2$: indeed $A-D=B-B_r-LI$, whose squared norm is at most $\norm{B-B_r}{F}^2+nL^2$.

To group vertices with similar adjacency rows we need a bound that is independent of the truncation rank. The \emph{factorization norm} of a real matrix $B$ is
\[
\gamma_2(B)=\inf_{B_{ij}=\langle u_i,v_j\rangle}\max_i\norm{u_i}{2}\max_j\norm{v_j}{2}.
\]
For an $a$-by-$b$ matrix $D$ we have $\norm{D}{*}\le\sqrt{ab}\,\gamma_2(D)$ by factoring $D=UV^T$ and using $\norm{UV^T}{*}\le\norm{U}{F}\norm{V}{F}$. The factorization norm satisfies the triangle inequality and bounds the absolute value of every entry. For positive semidefinite $D$, $\gamma_2(D)=\max_i D_{ii}$.

On the representatives the unit shift means that only an upper bound for $D_{ii}$ is needed; a smaller diagonal causes no loss of positivity. On any set $I_0$ where $D_{ii}\le2$, the diagonal of $B_r[I_0]$ is bounded in terms of $M$ alone, since $(B_r)_{ii}=D_{ii}-F_{ii}+R_{ii}$. Also $\gamma_2(F)\le2\norm{u}{\infty}$ (put $u=0$ in the full-space case). Thus
\begin{equation}\label{eq:unified-factor}
 \gamma_2(D[I_0])\le K_M,
\end{equation}
by the triangle inequality and the PSD factorization formula. In particular the bound does not depend on $r$ or on the accuracy of the truncation.

\subsection{Recovering a partition from the factorization norm}\label{sec:margin}
The factorization norm plays two roles: it characterizes the minimum full-space repair budget and, when bounded on an approximant, controls the size of an approximate partition.
The factorization norm agrees with the \emph{Schur multiplier norm} on finite matrices, namely the norm of the map $C\mapsto B\circ C$ for the operator norm. The norm of $A+I$ has been studied by Ortiz and Paulsen~\cite{OP}.
Structural results for bounded factorization norm or \emph{normalized trace norm} (for an $a$-by-$b$ matrix $B$, $\norm{B}{*}/\sqrt{ab}$) appear in~\cite{BHT}; decompositions of bounded-norm \emph{Boolean matrices} are developed in~\cite{BGHJN,Carenini,GH}.

The following constant-diagonal identity is a special case of the self-adjoint Schur multiplier norm formula in~\cite{Christensen}.
\begin{lemma}\label{lem:factoridentity}
For a symmetric real matrix $B$ of constant diagonal $\ell\ge0$, let $r$ be the minimum of $\max_i R_{ii}$ over $R\succeq0$ with $B+R\succeq0$. Then $\gamma_2(B)=\ell+2r$.
\end{lemma}
\begin{proof}
For a feasible $R$, the PSD factorization norm formula gives $\gamma_2(B)\le\gamma_2(B+R)+\gamma_2(R)=\ell+2\max_iR_{ii}$. Conversely choose $B=UV^T$ with both maximal squared row norms at most $\gamma_2(B)+\epsilon$, using a balanced rescaling (the zero matrix is immediate). Set $P=(U+V)(U+V)^T/4$ and $R=(U-V)(U-V)^T/4$. Symmetry gives $P-R=B$. The sum of their diagonal entries at each vertex is at most $\gamma_2(B)+\epsilon$, and the difference equals $\ell$. Thus $R$ is feasible with diagonal at most $(\gamma_2(B)+\epsilon-\ell)/2$. Let $\epsilon\to0$.
\end{proof}

In particular, Lemma~\ref{lem:factoridentity} gives
\[
\gamma_2(A+LI)=L+2\rho(A,L).
\]
If $\gamma_2(A+LI)\le L+2M$, the triangle inequality gives only
$\gamma_2(A+I)\le2L+2M-1$. For fixed $M$ and
$1\le L=o(n^{1/4})$, our reduction gives, after $o(n^2)$
edge edits, $\gamma_2(A_H+I)\le1+2M+o(1)$ while retaining
the prescribed repair on the representatives up to a vanishing
diagonal increment.

For a partition $\mathcal P$ of a finite index set, let $T=\sum_{S\in\mathcal P}\ones_S\ones_S^T/|S|$ be the orthogonal projection onto vectors constant on its parts. We call $T$ the \emph{block-average projection}; for a square matrix $A$, the entries of $TAT$ are the averages of $A$ on the corresponding part pairs.

Boolean matrices of bounded factorization norm have bounded VC-dimension (see~\cite{BHT}); the associated VC-dimension and forbidden-submatrix regularity results give polynomial-size approximate partitions~\cite{AFN,FPS,LS}. For related results on blocky matrices supported on the one-entries, see Goh and Hatami~\cite{GHBlock}. Here only an approximant has bounded factorization norm, and we control its error in mean square. The vector concentration result of Beke, Goh, Hatami, Jaffe and Naylor~\cite{BGHJN} is related to this approximation problem. We give a direct separation-and-sampling proof of the precise bound needed here. The key observation is that a bounded-norm factorization cannot realize all Boolean patterns on arbitrarily many columns with a fixed margin.

\begin{lemma}\label{lem:margin}
Suppose $A$ is a symmetric $n$-by-$n$ Boolean matrix and $D$ is a real matrix of the same size with $\gamma_2(D)\le K$, $\norm{A-D}{F}^2\le en^2$, where $K>0$ is fixed and $e\ge0$. Fix an integer $d>16(K+1)^2$. For every sufficiently small $\delta>0$, there is a partition with at most $O(\delta^{-d})$ parts and block-average projection $T$ satisfying
\begin{equation}\label{eq:marginflex}
\frac{\norm{A-TAT}{F}^2}{n^2}=O\bigl(\delta+e\delta^{-(d+2)}\bigr).
\end{equation}
The constants are uniform in $e,\delta,n$.
\end{lemma}
\begin{proof}
We use a separation-and-sampling argument of the type used in Boolean matrix clustering~\cite{AFN}. Let $\delta>0$ be small, $r_0=\lceil C_d\delta^{-d}\rceil$, and $s_0=\lceil4\delta^{-1}\log r_0\rceil$. Then $r_0>\sum_{j=0}^{d-1}\binom{s_0}{j}$ for sufficiently small $\delta$. Call a position \emph{bad} if $|A_{ij}-D_{ij}|>1/4$. There are at most $16en^2$ such positions. Call a row \emph{good} if it has at most $\delta^{d+2}n$ bad positions; the fraction of exceptional rows is at most $16e\delta^{-(d+2)}$.

Suppose $r_0$ good rows have pairwise \emph{Hamming distance} (the number of positions at which they differ) greater than $\delta n$. Sample $s_0$ columns independently with replacement. The probability of a collision of row patterns is at most $\binom{r_0}{2}\exp(-\delta s_0)=o(1)$, and that of any sampled bad position is at most $r_0s_0\delta^{d+2}=o(1)$. Thus a sample exists with distinct row patterns and no bad positions. By the Sauer--Shelah lemma~\cite{Sauer,Shelah}, some $d$ sample positions are \emph{shattered}, meaning that every Boolean pattern on them occurs among the sampled row restrictions. Repeated sampled columns cause no difficulty: two positions representing the same original column cannot belong to a shattered set. In particular the shattered positions are distinct original columns.

Choose factors $D_{ij}=\langle x_i,y_j\rangle$ with norms at most $\sqrt{K+1}$. For each sign vector $\sigma\in\{-1,1\}^d$ let $i_\sigma$ be a row realizing the pattern $(1+\sigma)/2$, and label the shattered columns by $j=1,\ldots,d$. Since the positions are good,
\[\sum_{j=1}^d\sigma_j(D_{i_\sigma,j}-1/2)\ge d/4.\]
Averaging over uniform signs cancels the constant and gives
\[d/4\le\sqrt{K+1}\,\mathbb E_\sigma\norm{\sum_j\sigma_j y_j}{2}\le(K+1)\sqrt d,\]
contrary to the choice of $d$. Hence a maximal separated family of good rows has fewer than $r_0$ members and covers the good rows at radius $\delta n$.

Partition good rows by their representatives, with exceptional rows in one additional part if necessary. Within each good part $S$, squared Euclidean row distances are at most $2\delta n$. Writing $A_{i,*}$ for row $i$ and $\bar A_{S,*}$ for the mean of the rows in $S$, the variance identity
\[\sum_{i\in S}\norm{A_{i,*}-\bar A_{S,*}}{2}^2=\frac1{2|S|}\sum_{i,j\in S}\norm{A_{i,*}-A_{j,*}}{2}^2\]
bounds the good-row variance by $\delta n^2$. The exceptional-row variance is at most $n$ times the number of exceptional rows, by comparison with zero. With $T$ the orthogonal block-average projection, the decomposition $A-TAT=(I-T)A+TA(I-T)$ and symmetry bound its squared Frobenius norm by twice the row variance. The exceptional fraction is $O(e\delta^{-(d+2)})$. The construction has at most $r_0+1=O(\delta^{-d})$ parts, giving \eqref{eq:marginflex}.
\end{proof}

\subsection{A common representative lemma}\label{sec:representatives}
We first explain why it suffices to repair the graph on the representatives. Let $H$ be a clique blow-up of $F$, and let $U$ be its \emph{membership matrix}, with $U_{vi}=1$ if $v$ belongs to part $i$ and zero otherwise. Adding the identity fills the diagonal of each clique block, so
\[
 A_H+I=U(A_F+I)U^T.
\]
If $D$ repairs $F$ at unit shift, then $UDU^T$ repairs $H$ at unit shift with the same maximum diagonal entry. Indeed, $U^T$ sums coordinates within each part and hence preserves the total sum, so the congruence works in the zero-sum model as well. Conversely, selecting one vertex from each part restricts any repair of $H$ to a repair of $F$ without increasing the maximum diagonal entry. Thus $\rho_\star(A_H,1)=\rho_\star(A_F,1)$ in both models.

\begin{lemma}\label{lem:representatives}
Let $G$ have order $n$ and adjacency matrix $A$. Suppose $1/n\le e$ is sufficiently small, $I_0\subseteq V(G)$ with $|I_0|\ge(1-e)n$, and $D$ is a symmetric matrix on $I_0$ satisfying $D_{ii}\le1+e$, $\gamma_2(D)\le K$ and $\norm{A[I_0]-D}{F}^2\le en^2$. Suppose $R\succeq0$ and $D+R[I_0]$ is positive semidefinite on the chosen space. Fix an integer $d>16(K+1)^2$ and put $\delta=e^{1/(4(d+1))}$. Then the representative set, retraction and clique blow-up with the repair specified in Theorem~\ref{thm:main} exist with $O(\delta n^2)$ edits and $\lambda=O(\delta)$. The number of representatives is $O(\delta^{-d})$. All constants and the smallness threshold depend only on $K,d$.
\end{lemma}
\begin{proof}
Apply Lemma~\ref{lem:margin} at order $|I_0|\ge n/2$ with normalized error at most $4e$. It gives $O(\delta^{-d})$ parts with squared block-average error $O((\delta+e\delta^{-(d+2)})n^2)=O(\delta n^2)$. Discard parts smaller than $n\delta^{d+1}$ and split each part larger than $n\delta$ into nearly equal parts, using $\lceil s/(n\delta)\rceil$ pieces for a part of size $s$. The discarded vertices, including those outside $I_0$, number $O(n\delta)$. The retained parts have sizes between a constant multiple of $n\delta^{d+1}$ and $2n\delta$, and still number $O(\delta^{-d})$. Rounding is harmless since $n\delta^{d+1}\ge n^{3/4}$. At least one part remains for sufficiently small $e$. Restricting and refining a block-constant approximation cannot increase its total squared error.

Choose a representative independently and uniformly from each retained part, forming $X$. Let $Z_X$ be the off-diagonal part of $A[X]-D[X]$. Then
\[
 \mathbb E\norm{Z_X}{F}^2\le C e\delta^{-2(d+1)}=C\delta^{2(d+1)}.
\]
On a cross-part rectangle of density $p$, the expected proportion of ordered discrepancies between $A$ and the adjacency of the sampled representatives is $2p(1-p)$. Hence the expected cross-part edit cost is $O(\delta n^2)$. Completing each part to a clique costs $O(\sum_i |V_i|^2)=O(\delta n^2)$; assigning the discarded vertices to one retained part costs $O(\delta n^2)$ more. By Markov's inequality for the squared norm and for the edit cost, one choice has both $O(\delta n^2)$ edits and $\norm{Z_X}{F}=O(\delta)$.

The diagonal of $A[X]+I-D[X]$ is at least $-e$, and its off-diagonal part has operator norm at most $\norm{Z_X}{F}$. Since $D[X]+R[X]$ is positive semidefinite on the required space (by zero extension), $R[X]+\lambda I$ is feasible at unit shift with $\lambda=e+\norm{Z_X}{F}$. With $U$ the membership matrix of the final partition, set
\[
 A_H+I=U(A[X]+I)U^T,\qquad R_H=U(R[X]+\lambda I)U^T.
\]
Each representative remains in its own part, so the corresponding map is a retraction. Congruence preserves feasibility, also in the zero-sum model because $U^T$ maps zero-sum vectors to zero-sum vectors. This is precisely the asserted repair, with increment $\lambda UU^T$.
\end{proof}

\subsection{Fixed accuracy}
Can we approach the critical scale more closely? If we fix the desired accuracy in advance, we can take $L$ up to a small constant multiple of $n^{1/4}$. Moreover, the number of representatives is then bounded independently of $n$.

\begin{theorem}\label{thm:fixed}
For each $M\ge0$, there exist constants $c_M,C_M>0$ and an integer $d=d(M)\ge1$ such that for every $0<\epsilon\le1$, the following holds for all sufficiently large $n$, say $n\ge n_0(M,\epsilon)$. Let $G$ be a graph of order $n$, let $1\le L\le c_M\epsilon^{2(d+1)}n^{1/4}$, and let $R$ be a feasible repair at shift $L$ in either model, with $R_{vv}\le M$ for every $v\in V(G)$.

Then there exist a nonempty set $X\subseteq V(G)$, a retraction $\pi:V(G)\to X$, a clique blow-up $H$ of $G[X]$ with parts $\pi^{-1}(x)$, and an increment $\lambda$ such that
\[
d_{\rm edit}(G,H)\le\epsilon n^2,\qquad
0\le\lambda\le\epsilon,\qquad
|X|\le C_M\epsilon^{-d}.
\]
Moreover, the matrix defined by
\[
(R_H)_{uv}=R_{\pi(u),\pi(v)}+\lambda\mathbf1_{\{\pi(u)=\pi(v)\}}
\]
is a feasible repair of $H$ at unit shift in the same model. In particular,
\[
\rho_\star(A_H,1)=\rho_\star(A_{G[X]},1)\le M+\epsilon.
\]
\end{theorem}
In particular, if $L=o(n^{1/4})$, Theorem~\ref{thm:fixed} gives $d_{\rm edit}(G,H)=o(n^2)$ and $\lambda=o(1)$. This includes shifts such as $n^{1/4}/\log n$, which lie outside every fixed power range in Theorem~\ref{thm:main}. The admissible shift coefficient and the bound on the number of representatives have polynomial dependence on $\epsilon$ and $1/\epsilon$, respectively. The proof, however, gives no polynomial bound on $n_0(M,\epsilon)$ in $1/\epsilon$. The polynomial accuracy in Theorem~\ref{thm:main} therefore requires a separate argument.

\begin{proof}[Proof of Theorem~\ref{thm:fixed}]
Fix $K_M$ from \eqref{eq:unified-factor} and an integer $d>16(K_M+1)^2$. The constants in Lemma~\ref{lem:representatives} depend only on $M$ and this choice of $d$. Put $\delta=a\epsilon$ and $e=\delta^{4(d+1)}$, where $a=a(M)>0$ is sufficiently small that $e$ meets the smallness condition in Lemma~\ref{lem:representatives} and its two error bounds are at most $\epsilon n^2$ and $\epsilon$, respectively. By \eqref{eq:unified-tail} and the ensuing bound for $A-D$, with a constant $C_1=C_1(M)\ge1$, choose
\[
 r=\left\lceil (2C_1/e)^8\right\rceil,\qquad c=(e/(2C_1))^{1/2}=c_M\epsilon^{2(d+1)}.
\]
For $n$ large enough that $r\le n$ and $1/n\le e$, the hypothesis $L\le cn^{1/4}$ ensures $\norm{A-D}{F}^2\le en^2$. Write $B_r=VV^T$ with rows $v_i\in\mathbb R^r$, and let $R$ be the Gram matrix of $r_i$. Since $\tr B_r\le\sqrt r\norm{B}{F}=O_M(\sqrt r\,n)$, all but at most $en/2$ of the vectors $v_i$ lie in a fixed bounded ball. Partition this ball into finitely many cells of squared diameter at most $e/2$.

In one cell, let $S$ be the vertices with $D_{ii}>1+e$, and suppose $s=|S|>0$. Write $p_S=\ones_S^TA\ones_S/s^2$ and let $\operatorname{Var}_S$ denote the average squared distance to the mean. The row and column means of $F$ cancel in the difference between the diagonal and entry averages. Combining the variance identity with the full-space domination in \eqref{eq:unified-order}, valid in both models, gives
\[
 \frac1s\sum_{i\in S}D_{ii}
 =\frac1{s^2}\ones_S^TD\ones_S+\operatorname{Var}_S(v)-\operatorname{Var}_S(r)
 \le p_S+\frac Ls+\operatorname{Var}_S(v)-\operatorname{Var}_S(r).
\]
Since $p_S\le1$ and $\operatorname{Var}_S(v)\le e/2$, the diagonal average is at most $1+L/s+e/2$. Hence $s<2L/e$. There are only a fixed number of cells, so these exceptional vertices number $O_{M,r,e}(L)=o(n)$. Together with the initially discarded vertices, at most $en$ vertices are lost for large $n$.

On the remaining set $I_0$, equations~\eqref{eq:unified-order} and \eqref{eq:unified-factor} give all the hypotheses of Lemma~\ref{lem:representatives}. Its conclusion bounds $|X|$ by $O_M(\delta^{-d})=O_M(\epsilon^{-d})$ and proves the theorem. The finite covering only affects how large $n_0(M,\epsilon)$ must be, not the choice of $c$. The cells used above only count exceptional diagonal entries; the representative partition is obtained separately by Lemma~\ref{lem:representatives}.
\end{proof}

If the error $e$ decreases as a power of $n$, the rank in the preceding proof grows as a power of $n$. The bound of $2L/e$ exceptional vertices per cell then gives too little control over the total, since the covering number can grow exponentially in the rank. In Section~\ref{sec:recovery} we bound the total positive diagonal excess directly, at a cost of only $\sqrt{r+1}$ in the rank. This requires large nearly complete or nearly empty induced subgraphs. We will use fixed-accuracy recovery again in Section~\ref{sec:descent} to find a dense pair inside a graph of positive density.

\section{Signed densification}\label{sec:dense}
We need to increase density both in a graph and in the complement of a nearly complete induced subgraph. If $B=J-I-A$ is the complement adjacency matrix, then $-B=A+I-J$ agrees with $A+I$ on $\ones^\perp$. Thus the same zero-sum repair works for $-B$ at shift $L$. This accounts for the two signs in the next lemma.

We use \emph{ordered edge densities}: for nonempty vertex sets $X,Y$ of a graph with adjacency matrix $B$, put $p_{XY}=\ones_X^TB\ones_Y/(|X||Y|)$, including when $X=Y$. Thus $p(B)=2e(B)/m^2$ for a graph of order $m$. This is the density of ones in $B$: for $m\ge2$, it equals $(m-1)/m$ times the usual graph edge density $e(B)/\binom m2$. Diagonal positions contribute zero. Unless indicated otherwise, all density estimates use the order of the actual induced graph. For distinct vertices $u,v$, the \emph{codegree} is $|N(u)\cap N(v)|=(B^2)_{uv}$, where neighbourhoods are in the graph under consideration; the diagonal entry $(B^2)_{uu}$ equals the degree of $u$.

We follow the spectral-moment densification argument of~\cite{JMTZ,Yip}. A bounded-diagonal repair, however, need not control individual negative eigenvalues. For $K_{s,s}$ the negative third moment is $s^3$, although a rank-one repair of diagonal $1/2$ makes its adjacency matrix positive semidefinite. We bound the negative third moment using an auxiliary repair of the signed matrix and a weighted codegree estimate. The order of the quantifiers in the following lemma is needed for the budget descent in Section~\ref{sec:descent}.
\begin{lemma}\label{lem:sd}
Fix $M\ge0$ and $0\le g_0<1/4$. There exists $c_*=c_*(M,g_0)>0$ such that for every $\zeta>0$ there are $b>0$ and $N_0$ with the following property. Let $B$ be an adjacency matrix of order $N\ge N_0$, and let $1\le L\le N^{g_0}$, $\sigma\in\{-1,1\}$. Suppose $\sigma B+LI$ admits a PSD repair of diagonal at most $M$, in either the full-space or zero-sum model. If $p(B)\ge N^{-b}$, there is an induced subgraph $F$ of order at least $N^{1-\zeta}$ and density at least $c_*$. In particular, $c_*$ is independent of $\zeta$.
\end{lemma}
\begin{proof}
The proof compares the absolute third spectral moment with the triangle count. We choose an induced subgraph of order $m$ and density $p$ and isolate its high-degree vertices. For the resulting matrix a nuclear-norm approximation gives an $\Omega(m^3p^{2+q})$ lower bound on the absolute third moment, whereas the induced edge-count bound gives an $O(m^3p^{2+\alpha})$ upper bound on the triangle count, for exponents $q<\alpha$ chosen below. The main step is to bound the negative third moment using an auxiliary repair of controlled Frobenius norm and a weighted codegree estimate. The resulting comparison, with $\alpha>q$ and a negligible shift error, forces $p$ to be bounded away from zero.

By Lemma~\ref{lem:conditional}, it suffices to work with full-space repairs with the enlarged fixed budget $\widehat M$ in both signs. Fix $g_0<g<g_1<1/4$. Since $g_1<1/4$, we have $g_1/(1-3g_1)<1$. We may therefore choose $q$ attainable in Lemma~\ref{lem:approx} at $g_1$ and then $\alpha$ so that $g_1/(1-3g_1)<q<\alpha<1$.

Fix the approximation tolerance $1/64$, and choose $b_0>0$ in its allowed window such that $b_0(1+q)<1-2g$. The degree constant $D_0$ below depends only on $\alpha$. These choices precede $\zeta$. Choose $0<\zeta_0<\min(\zeta,1)$ with $g_0<(1-\zeta_0)g$ and $0<b<\min\{\zeta_0(1-\alpha),(1-\zeta_0)b_0\}$.

Let $p_0$ be the initial density. Maximize $2e(F)/|F|^{1+\alpha}$ over nonempty induced subgraphs. Write $m=|F|$ and $p=p(F)$. Comparison with the whole graph gives $pm^{1-\alpha}\ge p_0 N^{1-\alpha}$, so $p\ge p_0$ and $m\ge Np_0^{1/(1-\alpha)}\ge N^{1-\zeta_0}$. Every $S\subseteq V(F)$ satisfies $2e(F[S])\le pm^{1-\alpha}|S|^{1+\alpha}$. In particular $L\le m^g$ and $p\ge m^{-b_0}$. Remove the vertices $X$ of degree exceeding $D_0mp$. Their number is at most $m/D_0$. If $X$ is nonempty, partition its complement into at most $2m/|X|$ sets of size at most $|X|$. The induced edge-count bound on each union with $X$ shows that at most $C_\alpha pm^2(|X|/m)^\alpha$ unordered edges touch $X$, including those inside $X$. Fix $D_0$ sufficiently large to make this at most $pm^2/4$. Pad the remaining graph with $|X|$ isolated vertices. Its adjacency matrix, denoted by $B$ for the rest of the proof, satisfies
\begin{equation}\label{eq:core}
 m^2p/2\le\norm{B}{F}^2\le m^2p,\quad \Delta(B)\le D_0mp,\quad
 2e(B[S])\le pm^{1-\alpha}|S|^{1+\alpha}.
\end{equation}
Restriction and zero padding preserve the signed full-space repair condition. We return the original induced graph $F$.

For $\sigma=1$, use Lemma~\ref{lem:approx} directly. For $\sigma=-1$ the complement adjacency $B'=J-I-B$ satisfies $B'+R+(L+1)I\succeq0$, with $L+1\le m^{g_1}$ for large $m$. Apply that lemma to $B'$ with the free tolerance parameter $z=p$, and subtract its approximant from $J-I$. In both cases we obtain a symmetric $H$ such that
\[\norm{B-H}{F}\le m\sqrt p/8,\qquad \norm{H}{*}\le C_0mp^{-q}.\]
Let $t=c_0mp^{1+q}$, where $c_0C_0\le1/8$, and let $B_{\rm lo}$ be the spectral truncation on $|\lambda_i(B)|<t$. By duality of nuclear and operator norms,
\[\norm{B_{\rm lo}}{F}^2=\langle B,B_{\rm lo}\rangle_F\le t\norm{H}{*}+\norm{B-H}{F}\norm{B_{\rm lo}}{F}\le m^2p/4.\]
Thus the remaining spectrum has square sum at least $m^2p/4$ and
\begin{equation}\label{eq:cubiclow}
\sum_i|\lambda_i(B)|^3\ge c_0m^3p^{2+q}/4.
\end{equation}
The induced edge-count bound on neighbourhoods in \eqref{eq:core} also gives
\begin{equation}\label{eq:triangle}
\tr B^3=\sum_v 2e(B[N(v)])\le D_0^{1+\alpha}m^3p^{2+\alpha}.
\end{equation}

Apply Lemma~\ref{lem:energy} to the original signed matrix $C=\sigma B+LI$ (not the complement used in the approximation). Uniformly in the density window,
\[L^2/(mp^{1+q})=o(1),\]
so in particular $L^2\le mp$ for large $m$. Choose the auxiliary $R_{\rm aux}$ with diagonal at most $2\widehat M$, and $K=\sigma B+R_{\rm aux}+LI\succeq0$. Lemma~\ref{lem:energy} gives
\begin{equation}\label{eq:energy}
\norm{R_{\rm aux}}{F}^2\le2(\norm{B}{F}^2+mL^2)+2m(\Delta(B)+L^2)\le(2D_0+6)m^2p.
\end{equation}
If $P_-$ is the orthogonal projection onto the span of the eigenvectors of $B$ with negative eigenvalues, put $X=BP_-B$. Then $0\preceq X\preceq B^2$ and $N_3:=\sum_{\lambda_i(B)<0}|\lambda_i(B)|^3=-\langle B,X\rangle_F$. The Boolean identity
\[B+L^2I=(K-R_{\rm aux})^{\circ2}=K^{\circ2}-2K\circ R_{\rm aux}+R_{\rm aux}^{\circ2}\]
and the Schur product theorem imply
\[N_3\le2\langle K\circ R_{\rm aux},X\rangle_F+L^2\tr X\le2\langle K\circ R_{\rm aux},B^2\rangle_F+L^2\tr B^2.\]
Here the second inequality uses the positive semidefiniteness of $K\circ R_{\rm aux}$, not entrywise nonnegativity of $X$. Expanding $K\circ R_{\rm aux}$ and using $|(R_{\rm aux})_{uv}|\le2\widehat M$ and entrywise nonnegativity of $B,B^2$ yields
\begin{equation}\label{eq:negative}
N_3\le4\widehat M\tr B^3+2\sum_{u,v}(R_{\rm aux})_{uv}^2(B^2)_{uv}+(4\widehat ML+L^2)\tr B^2.
\end{equation}

Put $k=\lceil mp\rceil$ and let $T_u$ consist of the column indices of the $k$ largest entries in row $u$ of $B^2$, breaking ties arbitrarily. Since $mp\ge1$ for large $m$, the maximum-degree and induced edge-count bounds in \eqref{eq:core} imply
\[
 C_u:=\sum_{v\in T_u}(B^2)_{uv}=\ones_{N(u)}^TB\ones_{T_u}
 \le 2e(B[N(u)\cup T_u])=O(m^2p^{2+\alpha}).
\]
The estimate holds also for overlapping sets. Writing $W_u=\sum_v(R_{\rm aux})_{uv}^2$, we bound the contributions from $T_u$ by $4\widehat M^2 C_u$, and those from its complement by $C_uW_u/k$. Summing and using \eqref{eq:energy} gives
\[
 \sum_{u,v}(R_{\rm aux})_{uv}^2(B^2)_{uv}\le\sum_u C_u(4\widehat M^2+W_u/k)=O(m^3p^{2+\alpha}).
\]
Combining \eqref{eq:cubiclow}, \eqref{eq:triangle}, and \eqref{eq:negative} with $\sum_i|\lambda_i(B)|^3=\tr B^3+2N_3$ yields
\[c_0/4\le C_1p^{\alpha-q}+C_2 L^2/(mp^{1+q}).\]
As the second term is uniformly $o(1)$ and $\alpha>q$, $p$ is bounded below by a positive constant depending only on the parameters fixed before $\zeta$. Decreasing that constant to at most $1/4$ gives the asserted $c_*$. The original $F$ has order at least $N^{1-\zeta}$ and density $p$, completing the proof.
\end{proof}

\section{Budget descent and homogeneous blocks}\label{sec:descent}
To lower the budget on a subset we would like to move its Gram vectors closer to the origin. If $x$ is supported on that subset and $\ones^Tx=0$, then for every vector $a$,
\[
 \sum_i x_i(r_i-a)=\sum_i x_i r_i.
\]
Thus a common translation on the subset preserves the quadratic form on these tests. We use the translated vectors only to find structure locally, keeping the prescribed repair for the final recovery. When two vertex sets have well-separated Gram means, a translation reduces the maximum squared norm on a substantial subset of one of them. The next lemma uses a norm-decreasing translation, related to the Hilbert-space averaging lemma of Goh and Hatami~\cite{GH}. Related norm-decreasing arguments appear in the quantitative idempotent theory of Green and Sanders~\cite{GS} and the integer-kernel work of Carenini~\cite{Carenini}.
\begin{lemma}\label{lem:descent}
Suppose $R$ is a feasible zero-sum repair at shift $L$, with $R_{vv}\le\mu\le M$. Let $X,Y$ be disjoint nonempty vertex sets and $z=\ones_X/|X|-\ones_Y/|Y|$. If $-z^T(A+LI)z\ge\kappa>0$, then some subset $U$ of one of $X,Y$, of size at least $c_{M,\kappa}\min(|X|,|Y|)$, admits a zero-sum repair at shift $L$ with diagonal at most $\mu-\kappa/16$.
\end{lemma}
\begin{proof}
Represent $R$ as the Gram matrix of $r_v$. The difference of the means on $X,Y$ has squared norm $z^TRz\ge\kappa$. Choose a unit vector $a$ and one side such that its mean projection on $a$ is at least $\sqrt\kappa/2$. Put $\theta=\sqrt\kappa/4$ and $B_0=\sqrt{\max(M,1)}$. All projections are at most $B_0$, so a proportion at least $\theta/B_0$ of this side has projection at least $\theta$. On that subset set $r'_v=r_v-\theta a$. Then $\norm{r'_v}{2}^2\le\mu-\theta^2$. For every zero-sum vector supported on the subset, the Gram quadratic form is unchanged. The Gram matrix of $r'_v$ is the required repair.
\end{proof}
\begin{theorem}\label{thm:homogeneous}
Fix $M\ge0$, $0\le\gamma<1/4$, and $4\gamma<h<1$. There exist $\delta>0,n_0$ such that every graph of order $n\ge n_0$ with $\rho_\perp(A,L)\le M$ and $1\le L\le n^\gamma$ has a set $U$ with
\[|U|\ge n^h,\qquad 2\min\{e(G[U]),e(\overline{G[U]})\}\le |U|^2n^{-\delta}.\]
\end{theorem}
\begin{proof}
We seek two large sets whose cross-density exceeds the mean of their internal densities by a fixed amount. A dense pair either gives this discrepancy directly or yields a nearly complete set, inside which we amplify the complement. Each such discrepancy allows us to decrease the budget by a fixed amount $\Delta$ while retaining at least $s^{1-4\zeta}$ vertices from a graph of order $s$. We choose $\zeta$ small enough that the budget runs out before the order drops below $n^h$.

Fix $\gamma/h<g_0<1/4$ and use the constant $c_*$ in Lemma~\ref{lem:sd} for $M,g_0$. Set $\xi=c_*/1024$, $\tau=\xi/8$, $d_0=c_*/64$, $\kappa=\xi/2$ and $\Delta=\kappa/16$. Choose $J_0=\lfloor M/\Delta\rfloor+1$. Now choose $0<\zeta<1/4$ so that $(1-4\zeta)^{J_0}>h$, and finally choose $0<\delta<hb$ with $b$ from Lemma~\ref{lem:sd} at $\zeta$. Suppose there is no desired set. In particular every induced subgraph of order at least $n^h$ has both densities greater than $n^{-\delta}$.

We describe one descent step from a current induced subgraph of order $s\ge n^{(1-4\zeta)^j}$, $0\le j<J_0$, with a zero-sum witness of budget $\mu\le M$. All induced sets used below have order at least $s^{1-4\zeta}>n^h$ for sufficiently large $n$; this follows from the successive size estimates and $(1-\zeta)^3>1-4\zeta$. Hence their shift obeys $L\le m^{g_0}$ at actual order $m$, their relevant density is at least $m^{-b}$, and their order is much larger than $L$.

Apply Lemma~\ref{lem:sd} with positive sign to obtain $F$ of order $f\ge s^{1-\zeta}$ and density at least $c_*$. With the restriction of the current repair, apply Theorem~\ref{thm:fixed} at a fixed accuracy $\epsilon_*<c_*\tau/16$; its shift hypothesis holds for large $f$ because $L\le f^{g_0}$ and $g_0<1/4$. The recovered graph $H$ has a bounded number of parts, and $A_H+I$ is a block-constant Boolean matrix differing from $A_F$ in at most $2\epsilon_* f^2+f$ ordered positions. Discard parts smaller than $f^{1-\zeta}$, which together contain $o(f)$ vertices. The all-ones rectangles of $A_H+I$ on the remaining parts have total area at least $(c_*-2\epsilon_*-o(1))f^2\ge c_*f^2/2$. If every such rectangle had density less than $1-\tau$ in $F$, the number of discrepant positions would be at least $\tau c_* f^2/2$, a contradiction for sufficiently large $f$. Thus two parts $X,Y$, possibly equal, have sizes at least $f^{1-\zeta}$ and cross density at least $1-\tau$. Write $p_{XY},p_{XX},p_{YY}$ for the corresponding ordered densities in $F$.

If they are distinct and one internal density is at most $1-\xi$, then for $z=\ones_X/|X|-\ones_Y/|Y|$ we have
\[-z^TAz=2p_{XY}-p_{XX}-p_{YY}\ge\xi-2\tau=3\xi/4.\]
As $L\norm{z}{2}^2=o(1)$, the hypothesis of Lemma~\ref{lem:descent} holds with $\kappa$. Use the current witness, not its enlarged lift, to reduce the budget by $\Delta$.

Otherwise one obtains a set $T$ of order at least $f^{1-\zeta}$ and internal density at least $1-\xi$ (also when the two parts coincide). Delete vertices of complement degree exceeding $d_0|T|$. At most $\xi|T|/d_0=|T|/16$ are removed. On the remaining $T_0$ of order $m\ge15|T|/16$, the complement degree is at most $2d_0m$. Let $B=A(\overline{G[T_0]})$. Because $B=J-I-A[T_0]$, the restriction of the current witness is feasible for $-B$ at shift $L$ in the zero-sum model. The absence of the desired set guarantees complement density greater than $n^{-\delta}$. Lemma~\ref{lem:sd} with negative sign supplies $X\subseteq T_0$ of size at least $m^{1-\zeta}$ with complement density at least $c_*$. The complement degree bound implies $c_*|X|\le2d_0m$, hence $|X|\le m/32$. Choose $Y$ of the same size uniformly from $T_0\setminus X$. There is a choice with $G$-cross density at least $1-2d_0m/(m-|X|)\ge1-4d_0$. Since $p_{XX}\le1-c_*$ and $p_{YY}\le1$, we obtain
\[-z^TAz\ge c_*-8d_0=7c_*/8.\]
Again the shift term is $o(1)$, and Lemma~\ref{lem:descent} reduces the budget by $\Delta$.

In both cases the new subset has order at least a fixed positive constant times $s^{(1-\zeta)^3}$ (or larger), hence at least $s^{1-4\zeta}$ for sufficiently large $n$. All intermediate orders satisfy the same lower bound; the fixed constants are absorbed by the strict exponent margin. The parameters $J_0,\zeta,b,\delta$ were chosen in that order, so all thresholds are uniform throughout the finitely many steps. Repeating $J_0$ times would give negative diagonal budget, impossible for a PSD matrix. This proves the theorem.
\end{proof}

\section{Polynomial recovery}\label{sec:recovery}
The nearly homogeneous blocks supply templates $0$ and $J_S$ whose traces on any restricted set of vertices are at most its size. On the vertices with positive diagonal excess, the contribution outside the range of the truncation together with the constant vector is nonpositive. Projecting onto this space therefore bounds the excess by the template approximation error at a cost of only $\sqrt{r+1}$. This allows us to apply the representative lemma of Section~\ref{sec:fixed} with polynomial accuracy.

\begin{lemma}\label{lem:excess}
Under the hypotheses of Theorem~\ref{thm:main}, there is a partition into sets $S$ and templates $H_S\in\{0,J_S\}$ such that
\[
 \mathcal E:=\sum_S\norm{A[S]+LI_S-H_S}{F}=O(n^{1-\omega})
\]
for some $\omega>0$ depending only on $M,\gamma$. For the matrix $D$ of Section~\ref{sec:fixed}, at any rank $r$,
\begin{equation}\label{eq:excess}
 \sum_i(D_{ii}-1)_+\le\sqrt{r+1}\,\mathcal E.
\end{equation}
\end{lemma}
\begin{proof}
Choose $\gamma<g<1/4$, $4g<h_0<1$, and a sufficiently small $a_0>0$ with $\gamma<(1-a_0)g$ and $h_*=(1-a_0)h_0>2\gamma$. While the remaining graph has order $N\ge n^{1-a_0}$, restrict the original repair to it and apply Theorem~\ref{thm:homogeneous}, since $L\le N^g$. Each extracted block $S$ has order at least $N^{h_0}\ge n^{h_*}$ and normalized defect $2\min\{e(G[S]),e(\overline{G[S]})\}/|S|^2$ at most $N^{-\delta_0}\le n^{-\delta_*}$, where $\delta_*=(1-a_0)\delta_0>0$. Stop with a remainder $Y$ of size less than $n^{1-a_0}$. Use $H_S=J_S$ for nearly complete blocks, and zero for nearly empty blocks and for the remainder. On each extracted block the summand defining $\mathcal E$ is at most $(L+1)\sqrt{|S|}+|S|n^{-\delta_*/2}$. The sum of $\sqrt{|S|}$ over the extracted blocks is at most $n^{1-h_*/2}$. The remainder contributes at most $L\sqrt n+n^{1-a_0}$. Thus the first claim holds with
\[
 \omega=\min\{h_*/2-\gamma,1/2-\gamma,\delta_*/2,a_0\}>0.
\]

Taking the trace over a whole block could allow diagonal deficits to cancel positive excess. We therefore restrict each block $S$ to $U=\{i\in S:D_{ii}>1\}$ and omit empty $U$. Let $P_U$ project orthogonally onto $\operatorname{ran}B_r[U]+\operatorname{span}(\ones_U)$; its rank is at most $r+1$. From $D=B_r+F-R$ we have
\[
 \tr((I-P_U)D[U])=-\tr((I-P_U)R[U])\le0.
\]
Indeed the $B_r[U]$ term vanishes and the $F[U]$ term has trace zero by cyclicity and $(I-P_U)\ones_U=0$. Using the full-space domination in \eqref{eq:unified-order}, we obtain
\begin{align*}
 \tr D[U]&\le\tr(P_UD[U])\le\tr(P_U(A[U]+LI_U))\\
 &\le |U|+\sqrt{r+1}\norm{A[S]+LI_S-H_S}{F}.
\end{align*}
The last inequality uses $\tr(P_U H_S[U])\le |U|$ and the Frobenius inner product bound. Subtract $|U|$ and sum over blocks to obtain \eqref{eq:excess}.
\end{proof}

\begin{proof}[Proof of Theorem~\ref{thm:main}]
Use Lemma~\ref{lem:excess} with $r=\lceil n^\omega\rceil$. The sum of positive diagonal excesses is $O(n^{1-\omega/2})$, so at most $O(n^{1-\omega/4})$ vertices have $D_{ii}>1+n^{-\omega/4}$. By \eqref{eq:unified-tail}, $\norm{A-D}{F}^2=O(n^{2-\beta_*})$ with $\beta_*=\min\{1/2-2\gamma,\omega/8\}>0$. Take $e=Cn^{-\beta_*}$ with a sufficiently large fixed $C$. For large $n$, the good set $I_0$ has size at least $(1-e)n$, its diagonal is at most $1+e$, and \eqref{eq:unified-factor} bounds the factorization norm there. Apply Lemma~\ref{lem:representatives} using \eqref{eq:unified-order}. Both normalized errors are $O(n^{-\eta})$ for some $\eta>0$ depending only on $M,\gamma$. For the finitely many smaller orders use the one-vertex representative blow-up $H=K_n$, $R_H=R_{xx}J$, $\lambda=0$, increasing the constant in the edit estimate. This proves the theorem.
\end{proof}

\section{Sharpness and local obstructions}\label{sec:sharp}
We now examine three limits of the reduction: the scale of the initial shift, the local obstructions allowed by the repair budget, and the loss required when the repair itself is prescribed.
\subsection{A spectral obstruction to shift reduction}\label{sec:obstruction}
\begin{theorem}\label{thm:sharp}
For each fixed $0<\gamma\le1/4$, there exists a sequence of graphs $G$ of orders $n\to\infty$, with shifts $L=\Theta(n^\gamma)$ satisfying $1\le L\le n^\gamma$ and $A_G+LI\succeq0$.

For every fixed $0<\theta<1$, there is a constant $c>0$ such that, for all sufficiently large graphs in the sequence, every graph $H$ on the same vertex set satisfying
\[
\rho_\perp(A_H,L_H)\le M_H,\qquad
M_H+L_H\le(1-\theta)L
\]
for some $M_H\ge0$ and $L_H\ge1$ satisfies
\[
d_{\rm edit}(G,H)\ge cnL^4.
\]
\end{theorem}
At $\gamma=1/4$, the edit lower bound is quadratic, even for zero input budget and any fixed target budget at unit shift. Since the input condition holds on the whole space and the obstruction holds on the zero-sum subspace, the scale $n^{1/4}$ is sharp in both models. For $0<\gamma<1/4$, the lower bound gives the necessary restriction $\eta\le1-4\gamma$ in Theorem~\ref{thm:main}.

The construction is due to de Caen~\cite{deCaen} and also witnesses the critical scale in Yip's theorem~\cite{Yip}. Using its spectral data, we obtain a projection-trace estimate that obstructs a proportional reduction of the combined shift and repair budget.

In the following parametrization $q=2^j$ with $j\ge2$, the construction has order $m=q^4/2$ and \emph{Seidel matrix} $S=J-I-2A_0$ with eigenvalues
\[
\begin{array}{c|r}
\text{eigenvalue}&\text{multiplicity}\\\hline
q^3/2+q^2-q-1&1\\
q^3/2-q-1&q^2-1\\
q^2-q-1&q^2/2-1\\
-q-1&(q^2/2-1)(q^2-1).
\end{array}
\]
Let $G$ be the complementary graph with adjacency matrix $A=(J-I+S)/2$ and take $L=(q+2)/2$. The matrix $F=I+S/(q+1)$ is PSD of rank $d=3q^2/2-1$, and
\[A+LI=J/2+(q+1)F/2\succeq0.\]
We have $1\le L\le m^{1/4}$ and $m=\Theta(L^4)$, $d=O(L^2)$. No regularity assumption on the construction is needed. Let $Q=I-J/m$ and $P$ be the projection onto the image of $Q(A+LI)Q$. Put $r=\rank P\le d$. Since $P\preceq Q$, the form $QAQ$ on the image of $Q-P$ equals $-LI$. Thus, with $\bar d=\ones^TA\ones/m\le m-1$,
\begin{equation}\label{eq:obstrace}
\tr(PA)=L(m-1-r)-\bar d=(1-o(1))mL.
\end{equation}

Suppose $H$ on these $m$ vertices admits a zero-sum repair $R_H$ of diagonal at most $M_H$ at shift $L_H$. The matrix $K_H=Q(A_H+R_H+L_HI)Q$ is PSD, so $\tr(PK_H)\le\tr K_H$. Using $\tr(QA_HQ)\le0$, $\tr(QR_HQ)\le mM_H$ and $\tr(PR_H)\ge0$ yields
\[\tr(PA_H)\le mM_H+(m-1-r)L_H.\]
If $M_H+L_H\le(1-\theta)L$, then for fixed $0<\theta<1$ and sufficiently large $q$,
\[\tr(P(A-A_H))\ge\theta mL-L(1+r)-m\ge\theta mL/2.\]
In particular $r>0$ for such $q$. Cauchy--Schwarz gives
\[2d_{\rm edit}(G,H)=\norm{A-A_H}{F}^2\ge \frac{\theta^2m^2L^2}{4r}=\Omega_\theta(m^2).\]
This proves the critical assertion, including variable target parameters.

For this critical graph of order $m$, the Seidel spectrum gives $\norm{S}{\op}=O(m^{3/4})$, and hence $e(G)=m(m-1)/4+\ones^TS\ones/4=m^2/4+O(m^{7/4})$. For any partition $\mathcal P$ into nonempty parts, the cost of editing to its cluster graph is
\[
 e(G)+\sum_{C\in\mathcal P}\left(\binom{|C|}{2}-2e(G[C])\right)
 =e(G)-\tfrac12\sum_{C\in\mathcal P}\ones_C^TS\ones_C.
\]
The last sum is at most $m\norm{S}{\op}$, and deleting all edges is an admissible edit. Thus $d_{\rm cl}(G)=m^2/4+O(m^{7/4})$.

For $0<\gamma<1/4$, take $k=\lceil L^{1/\gamma}/m\rceil$ disjoint copies of this graph. Then $n=km=\Theta(L^{1/\gamma})$, $L\le n^\gamma$, and zero input repair is feasible. Any zero-sum repair of a target graph restricts to a zero-sum repair on each of the original components, by extending zero-sum vectors by zero. The same lower bound therefore holds within each component under the stated proportional reduction, and the total cost is at least $\Omega_\theta(km^2)=\Omega_\theta(nL^4)$. This proves Theorem~\ref{thm:sharp}.

\subsection{Local budget thresholds and cluster stability}\label{sec:thresholds}
\begin{theorem}\label{thm:local}
Fix a graph $F$ of order $f\ge2$, a budget $M\ge0$ and $0\le\gamma<1/4$, and choose either model. There exist constants $C,\eta>0$ such that every graph $G$ satisfying $\rho_\star(A_G,L)\le M$ and $1\le L\le n^\gamma$ can be made induced-$F$-free by at most $Cn^{2-\eta}$ edge edits if and only if $M<\rho_\star(A_F,1)$. If $M\ge\rho_\star(A_F,1)$, there are admissible graphs at distance at least $n^2/f^2$ from all induced-$F$-free graphs along an infinite sequence of orders.
\end{theorem}
\begin{proof}
Suppose $M<\rho_\star(A_F,1)$. For every sufficiently large admissible graph $G$, Theorem~\ref{thm:main} gives $H$ with $\rho_\star(A_H,1)<\rho_\star(A_F,1)$. A feasible repair restricts to every induced subgraph (in the zero-sum model extend test vectors by zero), so $H$ is induced-$F$-free. The edit bound is $O(n^{2-\eta})$ for a fixed $\eta>0$. Smaller orders are covered by enlarging the constant, since $\rho_\star(A_F,1)>0$ implies that $F$ has an edge and the edgeless graph is induced-$F$-free.

Conversely, if $M\ge\rho_\star(A_F,1)$, the clique blow-up of $F$ with all parts of size $t$ is admissible at unit shift. Each of its $t^f$ \emph{transversals} (sets containing one vertex from each part) induces $F$, and an edge edit affects at most $t^{f-2}$ of these transversals. At least $t^2=n^2/f^2$ edits are therefore necessary to make the graph induced-$F$-free. This proves the threshold.
\end{proof}

By Lemma~\ref{lem:factoridentity}, the full-space value $1/7$ is equivalent to Levene's computation $\gamma_2(I+A_{P_3})=9/7$~\cite{Levene}. We give the two rank-one repairs explicitly. For the three-vertex path, with its centre first, put
\[B=A_{P_3}+I=\begin{pmatrix}1&1&1\\1&1&0\\1&0&1\end{pmatrix}.\]
The two tests following Theorem~\ref{thm:bis} give the lower bounds $1/7$ and $1/8$ in the respective spaces. Let $s=(1,-1,-1)^T$. The repair $ss^T/7$ is feasible in the full-space model: $B+ss^T/7$ acts as the identity in the antisymmetric endpoint direction, and its restriction to the orthogonal complement is represented by
\[\frac17\begin{pmatrix}8&6\sqrt2\\6\sqrt2&9\end{pmatrix}\succeq0.\]
For the zero-sum model use $ss^T/8$. On a zero-sum vector $(c,a,b)$, its corrected quadratic form equals $-2ab+c^2/2=(a-b)^2/2\ge0$. Hence the two lower bounds are exact.

For $F=P_3$, the preceding blow-up argument gives $d_{\rm cl}\ge m^2$ when each part has order $m$. Deleting one centre--endpoint cross block attains the bound, so $d_{\rm cl}=m^2=n^2/9$.

\begin{corollary}\label{cor:cluster}
Fix $M\ge0$ and $\gamma\ge0$. Put $m_\star=1/7$ in the full-space model and $m_\star=1/8$ in the zero-sum model. There exists $\eta>0$ such that
\[
d_{\rm cl}(G)=O(n^{2-\eta})
\]
uniformly over all $n$-vertex graphs satisfying $\rho_\star(A_G,L)\le M$ for some $1\le L\le n^\gamma$ if and only if
\[
M<m_\star,\qquad \gamma<1/4.
\]
Outside this range, there are admissible graph sequences with $d_{\rm cl}(G)=\Omega(n^2)$.
\end{corollary}

\begin{proof}[Proof of Corollary~\ref{cor:cluster}]
For $\gamma<1/4$, apply the induced-subgraph threshold with $F=P_3$ and the two budget computations, since induced-$P_3$-free graphs are precisely the disjoint unions of cliques. If $\gamma\ge1/4$, the zero-budget critical sequence in Theorem~\ref{thm:sharp} is admissible and is quadratically far from every cluster graph, which has zero budget at shift one. This proves the equivalence.
\end{proof}

\subsection{Necessary loss for a prescribed repair}\label{sec:witnessloss}
The distinction between preserving a specified repair and preserving the minimum budget is already visible on a blow-up of $P_3$.
\begin{proposition}\label{prop:witnessloss}
Let $n=3t$, $t\ge1$, and let $G$ be the equal-part clique blow-up of $P_3$. In the full-space model put $m_\star=1/7$ and $a_*=32/17$, and in the zero-sum model put $m_\star=1/8$ and $a_*=5/3$. For every $1<L<1+m_\star(n-1)$ there exists a positive definite feasible repair $R$ at shift $L$ with $R_{vv}=m_\star$, such that the following holds. If $X\subseteq V(G)$ and a clique blow-up $H$ of $G[X]$ with membership matrix $T$ has $d_{\rm edit}(G,H)<n^2/9$ and $T(R[X]+\lambda I)T^T$ is feasible at unit shift in the same model for some $\lambda\ge0$, then
\[\lambda\ge a_*\frac{L-1}{n-1}.\]
In contrast, $G$ admits a different repair of budget $m_\star$ at unit shift without any edge edits.
\end{proposition}
\begin{proof}
Order the three parts with the centre first and write $B=A_{P_3}+I_3$, $s=(1,-1,-1)^T$ and $w=U_0s$, where $U_0$ is the membership matrix of the original blow-up. The computations in Section~\ref{sec:thresholds} show that $R_*=m_\star ww^T$ is feasible at unit shift in the respective model. Set $\delta=(L-1)/(n-1)$ and
\[R=(m_\star-\delta)ww^T+\delta I_n.\]
Since $0<\delta<m_\star$, the matrix is positive definite and has diagonal $m_\star$. Furthermore,
\[A+R+LI=A+R_*+I+(L-1+\delta)I-\delta ww^T.\]
The last two terms form a PSD matrix because $L-1+\delta=n\delta$ and $\norm{w}{2}^2=n$. Feasibility follows in both models.

By the equal-part blow-up argument in Section~\ref{sec:thresholds}, $d_{\rm cl}(G)=t^2$. Hence any $H$ as in the statement is not a cluster graph. If its representative graph were induced-$P_3$-free, so would be its clique blow-up, a contradiction. Restrict the output repair to the representatives and then to an induced $P_3$ among them; restriction preserves feasibility, also for zero-sum tests. In centre-first order the required inequality on this path is positivity of
\[B+(m_\star-\delta)w'w'^T+(\delta+\lambda)I_3,\]
on the relevant space, where $w'$ is the restriction of the original sign vector. Use $x=(3,-2,-2)^T/7$ in the full-space model and $x=(2,-1,-1)^T/4$ in the zero-sum model. In both cases $\norm{x}{1}=1$, $x^TBx=-m_\star$, and $|x^Tw'|\le1$. Consequently,
\[0\le x^T\bigl(B+(m_\star-\delta)w'w'^T+(\delta+\lambda)I_3\bigr)x\le-\delta+(\delta+\lambda)\norm{x}{2}^2.\]
The respective squared norms are $17/49$ and $3/8$, giving $\lambda\ge(32/17)\delta$ and $\lambda\ge(5/3)\delta$. Finally $R_*$ is the required alternative unit-shift repair.
\end{proof}
For fixed $0<\gamma<1/4$ and $L=\Theta(n^\gamma)\le n^\gamma$ on this sequence, the proposition forces $\lambda=\Omega(n^{\gamma-1})$ whenever the edit distance is $o(n^2)$. Thus a prescribed repair may require a positive diagonal increment, even though the minimum budget can be preserved by choosing a new repair.

\section{A spectral criterion for cluster stability}\label{sec:further}
Within the fixed subcritical power range, the negative spectrum on the zero-sum subspace gives a criterion for cluster stability even above the local budget thresholds. Moreover, polynomial proximity to a cluster graph permits recovery without any loss in the prescribed repair.
The local obstruction is an induced three-vertex path; the spectral test using coefficients $1,-2,1$ and the induced-path edit bound are from Xu and Zhou~\cite{XZ}; a related ordinary-eigenvalue obstruction for three blown-up sets is given in~\cite{BHT}. Here we use polynomial recovery and the adjustable partition estimate to obtain a uniform quantitative conclusion even when the negative spectrum is of linear order.

Let $p_3(F)$ denote the number of unordered induced copies of $P_3$ in an $m$-vertex graph $F$. By Xu and Zhou~\cite[Lemma~3.2]{XZ},
\begin{equation}\label{eq:p3-edit-uniform}
 d_{\rm cl}(F)\le3\sqrt{m p_3(F)}.
\end{equation}

\begin{lemma}\label{lem:pathcount}
Let $A$ be the adjacency matrix of a graph $G$ of order $m$ with $QAQ\succeq-\ell Q$, $\ell\ge1$. For a block-average projection $T$ let $Y$ be the union of parts smaller than $32\ell$. Then the number $p_3(G)$ of unordered triples inducing $P_3$ (abbreviated $p_3$) satisfies
\[
 p_3\le m^2|Y|+256m\norm{A-TAT}{F}^2.
\]
\end{lemma}
\begin{proof}
For an induced path disjoint from $Y$, with centre $v$ and ends $u,w$, let $z=2e_v-e_u-e_w$. Then $Tz$ is zero-sum with $\norm{Tz}{2}^2\le16/(32\ell)$, even when some parts coincide. Hence $z^TTATz\ge-1/2$. If the off-diagonal approximation error on each of the three pairs were at most $1/16$, the same form would be at most $6-8+10/16=-11/8$, since the entries of $TAT$ lie in $[0,1]$. Each such path therefore contains a bad pair. There are at most $256\norm{A-TAT}{F}^2$ bad pairs, each in at most $m$ triples; paths meeting $Y$ number at most $m^2|Y|$.
\end{proof}

Above the budget threshold, cluster stability may fail even at unit shift. Nevertheless, within the entire subcritical class, the size of the negative spectrum on the zero-sum subspace detects proximity to a cluster graph. For $n\ge2$ put
\[\mu_\perp(G)=\max\left\{0,-\min_{\substack{x\perp\ones\\\norm{x}{2}=1}}x^TAx\right\},\]
and set $\mu_\perp(G)=0$ for $n=1$.
\begin{corollary}\label{cor:dichotomy}
Fix $M\ge0$ and $0\le\gamma<1/4$. There exist $c,C>0$ depending only on $M,\gamma$ such that every graph satisfying $\rho_\perp(A,L)\le M$ and $1\le L\le n^\gamma$ has
\[\frac{d_{\rm cl}(G)}{n^2}\le C\left[n^{-c}+\left(\frac{\mu_\perp(G)}n\right)^c\right].\]
For every graph, $\mu_\perp(G)\le1+\sqrt{2d_{\rm cl}(G)}$. Consequently, along any sequence in the above class with $n\to\infty$,
\[d_{\rm cl}(G)=o(n^2)\quad\Longleftrightarrow\quad\mu_\perp(G)=o(n).\]
\end{corollary}
\begin{proof}[Proof of Corollary~\ref{cor:dichotomy}]
We may assume $n\ge2$. Write $\mu=\mu_\perp(G)$. By Theorem~\ref{thm:main} take $D=A_H$ with $\norm{A-D}{F}^2=2d_{\rm edit}(G,H)=O(n^{2-\beta})$ for some $\beta>0$. Since $H$ admits a bounded-diagonal repair at unit shift, the factorization norm bound (using Lemma~\ref{lem:conditional} if necessary) gives $\gamma_2(D)\le K$ for a fixed $K$. Choose an integer $d>16(K+1)^2$. With normalized approximation error $e=O(n^{-\beta})$, Lemma~\ref{lem:margin} supplies, for sufficiently small $\delta>0$, a partition with $O(\delta^{-d})$ parts and block-average projection $T$. By Lemma~\ref{lem:pathcount} with $\ell=\mu+1$, using the $O(\delta^{-d})$ parts and \eqref{eq:marginflex},
\[\frac{p_3(G)}{n^3}=O\left(\delta+n^{-\beta}\delta^{-(d+2)}+\delta^{-d}\frac{\mu+1}{n}\right).\]
Take $\delta=n^{-\beta/(d+3)}+((\mu+1)/n)^{1/(d+1)}$. If this exceeds the fixed small-parameter range of the lemma, the trivial bound $p_3(G)\le n^3$ gives the same estimate $p_3(G)/n^3=O(\delta)$, with a larger constant. Otherwise, both remaining terms on the right are at most $\delta$ by the choice of $\delta$. By \eqref{eq:p3-edit-uniform}, we obtain
\[\frac{d_{\rm cl}(G)}{n^2}=O\left(n^{-\beta/(2(d+3))}+\left(\frac{\mu+1}{n}\right)^{1/(2(d+1))}\right).\]
This proves the desired upper bound, for example with $c=\min\{\beta/(2(d+3)),1/(2(d+1))\}$. Here $\mu/n\le1$, since $\norm{A}{\op}\le n-1$, and the term $1/n$ can be absorbed in $n^{-c}$.

For the reverse inequality choose a closest cluster graph $H$. As $A_H+I\succeq0$,
\[\mu\le 1+\norm{A-A_H}{\op}\le1+\sqrt{2d_{\rm cl}(G)}.\]
Both estimates give the equivalence along graph sequences; the case $n=1$ is immediate.
\end{proof}

For a bounded-diagonal feasible repair $S$ in either model, $\mu_\perp(G)\le L+\norm{QSQ}{\op}\le L+\norm{S}{F}$. Thus $\norm{QSQ}{\op}=o(n)$ suffices for $d_{\rm cl}(G)=o(n^2)$, and a fixed power saving in this norm gives a polynomial edit saving. In particular, $\norm{S}{F}=O(n^\alpha)$ for any fixed $0\le\alpha<1$ suffices for polynomial cluster stability throughout the fixed subcritical power range. Xu and Zhou~\cite{XZ} prove qualitative cluster stability at a small constant multiple of the critical shift $n^{1/4}$ under the assumptions $S_{ii}\le2$ and $\norm{S}{F}\le n^{2/3}$ in the full-space model. Our result gives polynomial edit bounds throughout the fixed subcritical power range, allowing arbitrary fixed diagonal bounds and Frobenius norms $O(n^\alpha)$ for every fixed $\alpha<1$. In the full-space model, the corresponding conclusion for corrections with operator norm $O(n^\alpha)$, $\alpha<1/4$, also follows from Yip~\cite{Yip}; the zero-sum case is covered by the zero-budget case of Corollary~\ref{cor:cluster}.

Whenever $d_{\rm cl}(G)=O(n^{2-\tau})$ for fixed $\tau>0$, the structural conclusion of Theorem~\ref{thm:main} can in fact be obtained with $\lambda=0$, for any prescribed PSD repair. To see this, choose $0<a<\min(\tau/2,1)$ and $s=\lceil n^{1-a}\rceil$. Start with a closest cluster graph. Merge its cliques of order less than $s$ into parts of orders between $s$ and $2s$, except for a final remainder of order less than $s$ which can be absorbed into an existing part. Leave the larger cliques intact. The added cost is $O(ns)$: the merging of small cliques costs $O(ns)$ and the final absorption also costs at most $ns$. For sufficiently large $n$ this gives parts of size at least $s$ and no split cliques. All edges of $G$ between parts were absent in the original cluster graph. Sampling one representative uniformly from each part, independently, yields an expected $O(n^{2-\tau}/s^2)=o(1)$ edges among representatives. Hence there is a sample forming an independent set $X$. Its clique blow-up using these parts is within $O(n^{2-a})$ edits of $G$, and $UR[X]U^T$ is feasible at unit shift for any PSD $R$, since $A_H+I\succeq0$ (here $U$ is the membership matrix). This also covers the low-norm regime when the small-norm repair is not the one to be preserved. Finitely many small orders may be handled by taking a one-part blow-up and increasing the edit constant. At $L=1$ the original graph itself is always a zero-loss output, with $X=V(G)$.

\section{Cuts and bisections}\label{sec:bis}
\subsection{From penalized surplus to spectral recovery}
We return to the question of how much surplus a cut or a bisection must have. A small penalized surplus controls the quadratic form of $A+R$ only on sign vectors of the appropriate kind. To apply our recovery theorems we need a lower bound on the whole space or on $\ones^\perp$. The next lemma gives such a bound after deleting a few vertices. We can then use the recovered graph to exclude induced paths of order three at low budgets or to locate large sets that exhibit such a path when the graph is far from a cluster graph.

We adapt the saturation argument of Janzer, Tomon and Yip~\cite[Theorem~1.9]{JTY} to both models. To preserve balance in the zero-sum model, we round two coordinates at a time, as in pipage rounding~\cite{AS04}.
\begin{lemma}\label{lem:bsat}
Let $R\succeq0$ have diagonal at most $M$, let $0\le r\le n-2$ be an integer, and let $L>0$. Put $a_{\mathrm f}=1$ and $a_\perp=2$, with $n$ even in the zero-sum case. If
\[
4s_\star(G,R)+a_\star Mn<L(r+1),
\]
then some $F\subseteq V(G)$ of order $n-r$ has $A[F]+R[F]+LI$ positive semidefinite on the corresponding space.
\end{lemma}
\begin{proof}
Write $C=A+R$ and $R_{ij}=\langle r_i,r_j\rangle$, and let $\mathcal B_\star$ be the box $[-1,1]^n$, intersected with $\ones^\perp$ in the zero-sum case. In the full-space model the form $x^T(MI-C)x$ is convex in each coordinate, since $M-R_{ii}\ge0$. Rounding each coordinate to an endpoint without decreasing the form gives a sign vector. In the zero-sum model the form $x^T(2MI-C)x$ is convex along $e_i-e_j$ (where $e_i$ is the $i$th coordinate unit vector), since its coefficient along this direction is $4M+2A_{ij}-\|r_i-r_j\|_2^2\ge0$. Move two interior coordinates in opposite directions to an endpoint without decreasing the form. By parity, when $n$ is even there cannot be exactly one interior coordinate in a zero-sum box vector; iteration thus ends at a balanced sign vector. In both cases,
\begin{equation}\label{eq:balanced-box}
\max_{x\in\mathcal B_\star}-x^TCx\le4s_\star(G,R)+a_\star Mn.
\end{equation}
Indeed, the respective added diagonal term is nonnegative on the box and has value $a_\star Mn$ on every sign vector.

Suppose every set $F$ of order $n-r$ violates the conclusion. Among vectors $x\in\mathcal B_\star$ with $-x^T(C+LI)x\ge0$, choose one with a maximum number of saturated coordinates (coordinates of modulus one). Zero is a candidate. If at most $r$ coordinates are saturated, choose $n-r$ unsaturated coordinates and a nonzero vector $z$ supported on them with $z^T(C+LI)z<0$, with $\ones^Tz=0$ in the zero-sum model. Along $x+tz$ the negative quadratic form is strictly convex. The allowed interval in the box has zero in its interior, and one endpoint has value at least its value at zero. At that endpoint all previous saturations remain and at least one more coordinate is saturated, a contradiction. Hence at least $r+1$ coordinates are saturated and $-x^TCx\ge L\|x\|_2^2\ge L(r+1)$, contradicting~\eqref{eq:balanced-box}.
\end{proof}
Write $\operatorname{sp}(G)=\operatorname{sp}_0(G)$ and $b(G)=b_0(G)$ for the unpenalized maximum-cut and maximum-bisection surpluses, respectively.
Even without a penalty, the zero-sum condition cannot be replaced by a bound on the least eigenvalue, nor can ordinary cut surplus substitute for bisection surplus. For $G=K_m\sqcup K_{t,m-t}$, of order $n=2m$, let $a,b,c$ be the coordinate sums of a zero-sum vector $x$ on the smaller bipartite side, the larger side, and the clique. Then $a+b+c=0$ and
\[
 x^TA_Gx=(c-a)^2-3a^2-\norm{x_{K_m}}{2}^2\ge-3t\norm{x}{2}^2.
\]
For $t=1$ the least Rayleigh quotient on $\ones^\perp$ is thus at least $-3$, whereas the least eigenvalue is at most $-\sqrt{m-1}$. For $t=\lfloor\sqrt m\rfloor$, the same identity on balanced sign vectors gives $4b(G)\le m+3t^2$; a uniformly random bisection gives $b(G)\ge e(G)/(2(n-1))$. Hence $b(G)=\Theta(n)$, while $\operatorname{sp}(G)=t(m-t)/2+O(m)=\Theta(n^{3/2})$. In contrast, on even-order $d$-regular graphs one has $b(G)\le\operatorname{sp}(G)\le4b(G)$. Indeed, for a sign vector $x$ put $\bar x=\ones^Tx/n$ and $y=(x-\bar x\ones)/2$; then $y\in[-1,1]^n\cap\ones^\perp$ and $-x^TAx=-4y^TAy-dn\bar x^2\le16b(G)$ by the zero-penalty case of the box bound~\eqref{eq:balanced-box}.

\begin{proposition}\label{prop:brec}
Fix $M\ge0$ and a model (with $n$ even for bisections). For every $\epsilon>0$ there is $c>0$ such that, for all sufficiently large $n$, if $s_\star(G,R)\le cn^{5/4}$ and $R\succeq0$ has diagonal at most $M$, the recovery of Theorem~\ref{thm:fixed} holds in that model with this $R$, edit error at most $\epsilon n^2$, increment at most $\epsilon$, and $|X|=O_M(1+\epsilon^{-d})$ for the exponent $d=d(M)$ in that theorem. For fixed $\xi>0$ and $s_\star(G,R)\le n^{5/4-\xi}$, the structural recovery of Theorem~\ref{thm:main} holds with both normalized errors $O_{M,\xi}(n^{-\eta})$ for some $\eta>0$.
\end{proposition}
\begin{proof}
We may reduce $\epsilon$ to $1/2$ if necessary. Take $0<\epsilon<1$, $r=\lfloor\epsilon n/4\rfloor$ and $L=c_0(n-r)^{1/4}$ with $c_0$ from Theorem~\ref{thm:fixed} at accuracy $\epsilon/2$. For sufficiently small $c>0$ and large $n$, $4cn^{5/4}+2Mn<L(r+1)$ and $L\ge1$. Lemma~\ref{lem:bsat} therefore applies. Recover on $F$ and assign the remaining vertices to any representative, costing at most $rn$ further edits. The lifted repair still uses the original $R[X]$ by membership congruence, and the representative count is unchanged, giving the asserted bound by Theorem~\ref{thm:fixed}. No parity requirement on $|F|$ is needed for the spectral theorem.

For the polynomial assertion put $s=\min(\xi,1/8)$, $r=\lfloor n^{1-s/4}\rfloor$ and $L=n^{1/4-s/2}$. Then $L(r+1)\ge n^{5/4-3s/4}>4n^{5/4-s}+2Mn$ for large $n$, and $L\le(n-r)^{1/4-s/4}$. Apply Theorem~\ref{thm:main} on the set supplied by the lemma and extend as before. The extra edit fraction is $O(n^{-s/4})$.
\end{proof}

\begin{proof}[Proof of Theorem~\ref{thm:bis}]
Take $0<\epsilon<\min(\tau,m_\star-M)$ in Proposition~\ref{prop:brec}. The recovered graph cannot contain an induced $P_3$ by the budget calculations in Section~\ref{sec:thresholds}; hence it is a cluster graph. This proves (i) by contraposition, and the polynomial assertion of the proposition proves (ii) in the same way. For sharpness of the exponent take $R=0$ and the even-order critical graphs in Section~\ref{sec:obstruction}. They have $A+LI\succeq0$ with $L=O(n^{1/4})$, so both surpluses are at most $Ln/4$, while $d_{\rm cl}(G)=\Omega(n^2)$. Finally, let $G$ be the equal-part clique blow-up of $P_3$ with even part sizes and let $w$ equal $+1$ on the centre part and $-1$ on the endpoints. The rank-one repair $m_\star ww^T$ is feasible at unit shift in the respective model and has diagonal at most any $M\ge m_\star$. Thus $s_\star(G,R)\le n/4$. Taking half positive and half negative signs in each part attains equality, while $d_{\rm cl}(G)=n^2/9$.
\end{proof}

\subsection{Separation between cuts and bisections}

\begin{proposition}\label{prop:separation}
For every fixed $1/8\le M<1/7$, let $G$ be the equal-part clique blow-up of $P_3$ with part size $t$ divisible by six, $n=3t$, and let $w$ equal $+1$ on its centre part and $-1$ on both endpoint parts. For $R=Mww^T$,
\[
 d_{\rm cl}(G)=n^2/9,\qquad b_R(G)=n/4,\qquad
 \operatorname{sp}_R(G)\ge \frac n4+\frac{7(1-7M)}{324}n^2.
\]
In particular $\operatorname{sp}_R(G)=\Theta_M(n^2)$ along this sequence.
\end{proposition}
\begin{proof}
The edit distance was computed in Section~\ref{sec:thresholds}. The zero-sum repair at $M=1/8$ is feasible at unit shift and remains so for larger $M$, by adding a PSD matrix. As in the preceding proof, signs with zero sum in each part show $b_R(G)=n/4$. For an unrestricted sign vector choose the three part averages, in centre-first order, to be $y=(1,-2/3,-2/3)^T$; divisibility by six ensures these averages are attainable. Write $B=A_{P_3}+I_3$ and $u=(1,-1,-1)^T$. With membership matrix $U$, $A+R+I=U(B+Muu^T)U^T$. Since $y^TBy=-7/9$ and $(u^Ty)^2=49/9$, the surplus for these signs is
\[
 \frac n4-\frac{t^2}{4}y^T(B+Muu^T)y
 =\frac n4+\frac{7(1-7M)}{324}n^2.
\]
The ordinary surplus is at most $e(G)/2=O(n^2)$ because the penalty is nonnegative. The claimed order follows for fixed $M<1/7$.
\end{proof}

The general separation principle allows unrelated input and output repairs: the input budget may be arbitrarily large but fixed, whereas the output budget must lie below the sharp full-space threshold $1/7$. The proof uses fixed-accuracy recovery to extract a three-part induced-path witness.

\begin{theorem}\label{thm:uniform-separation}
Fix $M\ge0$, $0\le M'<1/7$, and $\tau>0$. There are constants $c,\delta>0$ and $N$, depending only on $M,M',\tau$, such that for every $n\ge N$ the following holds. If $G$ is an $n$-vertex graph with $d_{\rm cl}(G)\ge\tau n^2$ and there is a PSD matrix $R$ with $R_{ii}\le M$ and
\[
 b_R(G)\le c n^{5/4},
\]
then every PSD matrix $S$ with $S_{ii}\le M'$ satisfies
\[
 \operatorname{sp}_S(G)\ge\delta n^2.
\]
The input repair $R$ and output repair $S$ are unrelated; the constants are uniform over all admissible $S$.
\end{theorem}

For $M<1/8$, the hypothesis is vacuous for sufficiently small $c$ by Theorem~\ref{thm:bis}. For $M\ge1/8$ and $0<\tau\le1/9$, equal-part clique blow-ups of $P_3$ give nonvacuous examples along an infinite sequence of even orders. These examples have $d_{\rm cl}(G)=n^2/9$ and admit a rank-one penalty of diagonal $1/8$ with bisection surplus $n/4$. They also admit a rank-one penalty of diagonal $1/7$ with cut surplus $O(n)$, showing that the strict output threshold is best possible.

\begin{proof}[Proof of Theorem~\ref{thm:uniform-separation}]
We use the fixed-accuracy recovery consequence of Theorem~\ref{thm:fixed} and Proposition~\ref{prop:brec}: for every fixed $\varepsilon>0$, if $b_R(G)\le c_0n^{5/4}$ for a PSD repair of diagonal at most $M$, then, for a suitable $c_0=c_0(M,\varepsilon)>0$, there is a clique blow-up $H$ with at most $K=K(M,\varepsilon)$ parts and
\[
 d_{\rm edit}(G,H)\le\varepsilon n^2.
\]
The order $n$ is even; the induced graph to which the spectral recovery theorem is applied need not have even order.

Put $\Delta=1/7-M'>0$, $\eta=\Delta/2$, and $\beta=\tau^2/36$. Choose
\[
 0<\varepsilon\le\min\{1/2,\tau/2,\beta\eta/4\}.
\]
The fixed-accuracy recovery gives a clique blow-up $H$ with at most $K=K(M,\varepsilon)$ parts and edit error at most $\varepsilon n^2$. Since distance to a graph class is 1-Lipschitz under edit distance,
\[
 d_{\rm cl}(H)\ge d_{\rm cl}(G)-d_{\rm edit}(G,H)\ge\frac{\tau}{2}n^2.
\]
By~\eqref{eq:p3-edit-uniform},
\begin{equation}\label{eq:p3-many-uniform}
 p_3(H)\ge\frac{d_{\rm cl}(H)^2}{9n}\ge\beta n^3.
\end{equation}

Write the blow-up parts as $V_1,\ldots,V_k$, where $k\le K$, and put $a_i=|V_i|$. Set $\alpha=\beta/(8K)$. The total number of vertices in parts of size less than $\alpha n$ is at most $\beta n/8$, so at most $\beta n^3/8$ induced paths meet such a part. For distinct parts $V_i,V_j$, let $E_{ij}$ be the number of edge disagreements between $G$ and $H$ across that pair. Call the pair bad if $E_{ij}>\eta a_i a_j$. Since $\sum_{i<j}E_{ij}\le\varepsilon n^2$, the total $\sum a_i a_j$ over bad pairs is at most $\varepsilon n^2/\eta$. A fixed pair occurs in at most $n$ vertex triples, so at most $(\varepsilon/\eta)n^3\le\beta n^3/4$ induced paths meet a bad pair. By~\eqref{eq:p3-many-uniform}, at least $5\beta n^3/8$ induced paths avoid both small parts and bad pairs. Choose one, with centre part $C$ and endpoint parts $U,V$. Each has size at least $\alpha n$; the edge densities of $G$ between $C,U$ and $C,V$ are at least $1-\eta$, and that between $U,V$ is at most $\eta$.

Let $a=|C|$, $b=|U|$, and $d=|V|$. Define $q\in\mathbb R^n$ by
\[
 q_v=\begin{cases}3/(7a),&v\in C,\\-2/(7b),&v\in U,\\-2/(7d),&v\in V,\\0,&\text{otherwise.}\end{cases}
\]
Then $\|q\|_1=1$ and $\|q\|_\infty\le3/(7\alpha n)$. Since the three parts induce a $P_3$ blow-up in $H$, and missing internal edges only decrease $q^TA_Gq$, the density estimates give
\[
 q^TA_Gq\le\frac{9+4+4-24(1-\eta)+8\eta}{49}+O(n^{-1})
 \le-\frac17+\eta+O(n^{-1}).
\]
For every PSD $S$ with $S_{ii}\le M'$, a Gram representation and Cauchy--Schwarz imply
\[
 q^TSq\le\left(\sum_i|q_i|\sqrt{S_{ii}}\right)^2\le M'\|q\|_1^2=M'.
\]
Thus, uniformly over all such $S$,
\[
 q^T(A_G+S)q\le-\frac17+\eta+M'+O(n^{-1})=-\frac\Delta2+O(n^{-1}).
\]
For sufficiently large $n$, the right side is at most $-\Delta/3$. Put $z=(7\alpha n/3)q$, so $z\in[-1,1]^n$. It follows that
\[
 -z^T(A_G+S)z\ge\frac{49\alpha^2\Delta}{27}n^2.
\]
Applying the full-space box bound \eqref{eq:balanced-box} with penalty $S$ and budget $M'$ gives
\[
 4\operatorname{sp}_S(G)+M'n\ge\frac{49\alpha^2\Delta}{27}n^2.
\]
After increasing $N$ to absorb the linear term, we obtain the theorem, for example with $\delta=49\alpha^2\Delta/216$. Here $\varepsilon$ depends only on $\tau,M'$, then $K$ only on $M,\varepsilon$, and finally $\alpha,\delta,N$ only on $M,M',\tau$. The vector $q$ is independent of $S$; only the final sign vector may depend on $S$.
\end{proof}

\subsection{Beyond the cluster threshold}
Once the budget reaches $m_\star$, an induced $P_3$ can survive recovery. The next theorem describes how such paths can occur together before the budget reaches $1/6$.

\begin{theorem}\label{thm:next}
Fix $0\le M<1/6$ and choose either model, with $m_{\mathrm f}=1/7$ and $m_\perp=1/8$ as in Theorem~\ref{thm:bis}. Consider graph sequences satisfying one of the following conditions:
\[
 \rho_\star(A_G,L)\le M,\quad 1\le L=o(n^{1/4}),
 \qquad\text{or}\qquad
 s_\star(G,R)=o(n^{5/4}),\quad R\succeq0,\ R_{ii}\le M.
\]
In the latter condition the bisection model requires even $n$.
\renewcommand{\labelenumi}{(\roman{enumi})}
\begin{enumerate}
\item There is a graph $H$ on the same vertex set with $d_{\rm edit}(G,H)=o(n^2)$ and $\rho_\star(A_H,1)\le M$, all of whose components are cliques or clique blow-ups of $P_3$. The edit bound is $O_{M,\xi}(n^{2-\eta})$ for some $\eta>0$ when $L\le n^{1/4-\xi}$ or $s_\star(G,R)\le n^{5/4-\xi}$, respectively, for fixed $\xi>0$. The structural threshold $1/6$ is sharp in both models.
\item In either input class, $d_{\rm cl}(G)\le n^2/9+o(n^2)$, with the additive error $O(n^{2-\eta})$ in the fixed power ranges of~(i). For every $m_\star\le M<1/6$, the coefficient $1/9$ is attained along an infinite sequence of orders in each input class. In the zero-sum model this bound fails at $M=1/6$.
\item If $d_{\rm cl}(G)\ge n^2/9-o(n^2)$, then $G$ is within $o(n^2)$ edits of a clique blow-up of $P_3$ whose three part sizes differ by at most one. More precisely, for $D=(n^2/9-d_{\rm cl}(G))_+$ and $E=d_{\rm edit}(G,H)$ with $H$ as in~(i), the number of edits needed is $O(D+E)$.
\end{enumerate}
\end{theorem}

\begin{proof}
Theorems~\ref{thm:main} and~\ref{thm:fixed} and Proposition~\ref{prop:brec} give a recovery graph $H$ of unit-shift budget at most $M+o(1)$ with the asserted edit errors. On $P_4,C_4,K_{1,3}$ respectively the zero-sum vectors
\[
 (1,-2,2,-1),\qquad(1,-1,1,-1),\qquad(3,-1,-1,-1)
\]
(in path order, cycle order, and centre-first order) give $-x^T(A+I)x/\norm{x}{1}^2=1/6,1/4,1/6$. Thus all three graphs are excluded as induced subgraphs of $H$ for sufficiently large $n$.

Pereira and Palsberg~\cite{PereiraPalsberg} characterize a single clique substitution of $P_3$ (allowing empty parts) by exclusion of $P_4,C_4,3K_1$. In the connected $P_4$- and $C_4$-free setting, claw-freeness is equivalent to the exclusion of $3K_1$, as follows from the universal-vertex argument below. We give the short argument for the connected claw-free setting. For adjacent vertices the closed neighbourhoods are nested by inclusion, since incomparable ones give an induced $P_4$ or $C_4$. A maximum-degree vertex in a connected component is therefore universal: the closed neighbourhood of each of its neighbours is contained in its own, so no edge leaves it. Removing all universal vertices of a nonclique component leaves a disconnected graph, since otherwise the remaining graph would also have a universal vertex, which would have been universal before removal. There are exactly two remaining components, as three would give a claw with a universal vertex. Each is a clique, since two nonadjacent vertices in one and a vertex in the other would again give a claw. This gives the desired three nonempty clique parts.

For part sizes $a,b,c$, changing one pair of parts costs at most $\min(ab,bc,ca)\le(a+b+c)^2/9$ and makes the component a cluster graph. Summing over components and adding the recovery error gives (ii). The equal-part $P_3$ construction in the proof of Theorem~\ref{thm:bis} has unit-shift budget $m_\star$, penalized surplus $n/4$ and cluster distance $n^2/9$, proving the claimed sharpness on the interval.

To prove (iii), put $q=D+E$, so $d_{\rm cl}(H)\ge n^2/9-q$. We may assume $q<n^2/18$, since otherwise the bound is trivial. Let $s$ be the largest order of a nonclique component of $H$. Summing the bound in (ii) over the nonclique components of orders $s_i$ gives
\[
 n^2-9q\le 9d_{\rm cl}(H)\le\sum_i s_i^2\le sn.
\]
Thus $s>n/2$ and at most $9q/n$ vertices lie outside the chosen component. Write $a\le b\le c$ for its three part sizes, irrespective of which part is central. The other components contribute at most $(n-s)^2/9$ to the cluster distance. Hence
\[
 \frac{s}{6}\left(\frac s3-a\right)
 \le \frac12\left(\frac s3-a\right)\left(\frac{2s}3-a\right)
 =\frac{s^2}{9}-\frac{a(s-a)}2
 \le\frac{s^2}{9}-ab\le q.
\]
Here $b\le(s-a)/2$, and the last inequality follows from
$d_{\rm cl}(H)\le ab+(n-s)^2/9$. All three sizes are therefore $n/3+O(q/n)$. Choose three integer target sizes summing to $n$ and differing by at most one. If $3\mid n$, all three equal $n/3$. Otherwise $|a-n/3|\ge 1/3$, so $1=O(q/n)$ and the rounding error is absorbed in $O(q/n)$. Thus each part differs from its target size by $O(q/n)$. Move the surplus vertices and assign the $n-s$ exterior vertices to fill the deficits, retaining the same central part. Only $O(q/n)$ vertices are moved or assigned, so editing pairs incident with them costs $O(q)$ edits in $H$. Including the initial $E$ edits proves (iii).

The unit-shift budget of $H$ depends only on the counts $k,\ell$ of clique and nonclique components: by blow-up invariance it is the budget of $kK_1\sqcup\ell P_3$. This is nondecreasing in both coordinates by restriction. If it exceeded the fixed $M$ infinitely often, select an infinite subsequence of those indices with both counts nondecreasing (successively in each coordinate). Its first budget would be a fixed value strictly above $M$, contradicting the bound $M+o(1)$. This uses the freedom to choose a new repair and requires no further edits. In the fixed power ranges the same argument with the uniform error $O(n^{-\eta})$ gives the budget bound for all sufficiently large orders.

For sharpness, $P_4$ admits $ss^T/6$ with $s=(1,-1,1,-1)^T$. The corrected unit-shift form on $(a,b,b,a)$ and $(a,b,-b,-a)$ is respectively $2(a+b)^2+2b^2$ and $2(2a+b)^2/3$, with no mixed term by reflection. Equal clique blow-ups with even part sizes have both penalized surpluses at most $n/4$ and require at least $n^2/16$ edits to destroy all induced transversal paths, by the counting argument of Theorem~\ref{thm:local}. Thus the asserted component class cannot be recovered with $o(n^2)$ edits at $M=1/6$ in either model, even at $L=1$.

In the zero-sum model even the cluster distance bound fails at $1/6$. The claw admits $ss^T/6$ on the zero-sum space with $s=(1,-1,-1,-1)^T$; for leaf coordinates $a_i$ the corrected form is $\sum a_i^2-(\sum a_i)^2/3\ge0$. Its equal clique blow-ups with even part sizes have $b_R(G)=n/4$ for the lifted repair, and $d_{\rm cl}(G)=n^2/8$. Each transversal needs at least two pair changes, each edit affects at most $(n/4)^2$ transversals, and deleting two centre--leaf blocks suffices.
\end{proof}

\subsection{Rigidity at the bisection threshold}
The classification gives a large path component whenever the graph is quadratically far from cluster graphs and the penalized bisection surplus is small in the range $1/8\le M<1/7$. At $M=1/8$ the zero-sum test on this component exhausts the budget. We show how this determines the original penalty even outside the component.

\begin{proof}[Proof of Theorem~\ref{thm:rigidity}]
A large recovered path component supplies a negative test for the full-space form. At the zero-sum threshold, a different path test saturates the repair budget; the resulting local Gram rigidity then propagates to the exterior by a zero-sum test.
Use Theorem~\ref{thm:next} in the zero-sum model to obtain $H$ with $\rho_\perp(A_H,1)\le M$ and $d_{\rm edit}(G,H)=o(n^2)$. Then $d_{\rm cl}(H)=\Omega(n^2)$. If the nonclique components have orders $s_j$ and smallest part sizes $a_j$, then $d_{\rm cl}(H)\le\sum_j s_ja_j\le n\max_j a_j$. Hence at least one such component has three parts of linear order. Spread the weights $(3,-2,-2)/7$ uniformly over these parts, centre first, obtaining $q$ with $\norm{q}{1}=1$ and $\norm{q}{\infty}=O(n^{-1})$. Then $q^T(A_H+I)q=-1/7$ and $|q^T(A_G-A_H)q|\le2d_{\rm edit}(G,H)\norm{q}{\infty}^2=o(1)$. In fact, fix any $0\le M'<1/7$. For every PSD matrix $S$ with $S_{ii}\le M'$, we have $q^TSq\le M'\norm{q}{1}^2=M'$, so
\[
 q^T(A_G+S)q\le-1/7+M'+o(1),
\]
where the error is independent of $S$. Scaling $q$ into the full box by a fixed positive constant times $n$ and using~\eqref{eq:balanced-box} with budget $M'$ gives $\operatorname{sp}_S(G)=\Omega(n^2)$ uniformly over these matrices; the reverse order bound follows from $S\succeq0$. Taking $S=R$ and $M'=M$ proves the first assertion. The interval cannot include $1/7$, by the full-space optimal repair on the equal-part $P_3$ example.

Let $M=1/8$. Denote the three parts of the component just found by $C,U,V$ (centre first), and let $D_0$ be its exterior. Define $w$ to be $-1$ on $U,V$ and $+1$ elsewhere. Spread the weights $(2,-1,-1)/4$ uniformly over $C,U,V$ to obtain $x$. The path test controls the Gram vectors on this component; to control the remaining vertices we compare their mean with that of the centre. Put
\[
 y=n^{-1}\bigl(\ones_{D_0}-(|D_0|/|C|)\ones_C\bigr).
\]
Both vectors are zero-sum, with infinity norms $O(n^{-1})$ and bounded one-norms. We have $x^T(A_H+I)x=-1/8$ and $y^T(A_H+I)x=0$, because the centre and exterior entries of $(A_H+I)x$ vanish.

Consider any PSD matrix $S$ of diagonal at most $1/8$ and put $B_S=A_H+I+S$. Suppose $(x+ty)^TB_S(x+ty)\ge-\nu$ for all $|t|\le1$, where $0\le\nu\le1$. Then $-\nu\le x^TB_Sx=x^TSx-1/8\le0$. Also $|y^TB_Sy|=O(1)$ by the entrywise bound on $B_S$. For $\nu>0$, use $t=\pm\sqrt\nu$ in the quadratic inequality to obtain $|y^TB_Sx|=O(\sqrt\nu)$. For $\nu=0$, the same conclusion follows by letting positive and negative $t$ tend to zero. Thus $y^TSx=O(\sqrt\nu)$.

Write $S_{ij}=\langle r_i,r_j\rangle$ and $u=\sum_i x_i r_i$. Then $\norm{u}{2}^2=1/8+O(\nu)$. The deficit in the path test bounds the weighted variance of the signed Gram vectors. Since $\norm{x}{1}=1$ and $x_i=w_i|x_i|$, the weighted variance identity gives
\[
 \sum_{i\in C\cup U\cup V}|x_i|\norm{w_ir_i-u}{2}^2
 =\sum_i|x_i|\norm{r_i}{2}^2-\norm{u}{2}^2\le\nu.
\]
All the nonzero weights are at least $1/(4n)$, so the unweighted squared error on the component is $O(n\nu)$. As $|C|=\Omega(n)$, the centre average of $\langle r_i,u\rangle$ is $1/8+O(\sqrt\nu)$. Expanding $y^TSx$ gives
\[
 n^{-1}\sum_{i\in D_0}\langle r_i,u\rangle
 -\frac{|D_0|}{n|C|}\sum_{i\in C}\langle r_i,u\rangle=O(\sqrt\nu).
\]
Hence $\sum_{i\in D_0}\langle r_i,u\rangle=|D_0|/8+O(n\sqrt\nu)$, and the norm bound on $r_i$ yields $\sum_{i\in D_0}\norm{r_i-u}{2}^2=O(n\sqrt\nu)$. Writing the Gram factor as $wu^T+E$, we have $\norm{E}{F}=O(\sqrt n\,\nu^{1/4})$. Expansion of the Gram product, using $\norm{wu^T}{F}=O(\sqrt n)$ and $\norm{u}{2}^2=1/8+O(\nu)$, proves
\begin{equation}\label{eq:rigidity-internal}
 \norm{S-ww^T/8}{F}=O(n\nu^{1/4}).
\end{equation}

Apply this argument first to an exact zero-sum unit-shift repair $S=R_H$ of $H$ at budget $1/8$, with $\nu=0$. All exterior Gram vectors coincide. If there were another nonclique component, its induced $P_3$ would admit a zero-sum test with repair value zero and adjacency unit-shift value $-1/8$, a contradiction. Thus the chosen nonclique component is unique.

For the original matrix $S=R$, scaling $x+ty$ into the zero-sum box and applying~\eqref{eq:balanced-box} gives the hypothesis of the argument with
\[
 \nu=C_0\frac{\max\{b_R(G),0\}+n+d_{\rm edit}(G,H)}{n^2}=o(1)
\]
for a suitable fixed constant $C_0$, uniformly over $|t|\le1$. Here the edit error is controlled by the common infinity-norm bound, and the unit shift is nonnegative. In particular this does not require $R$ to repair $H$ at shift one. Equation~\eqref{eq:rigidity-internal} proves the desired Frobenius conclusion for the original penalty.

In particular, the endpoint conclusion also admits polynomial accuracy: if $M=1/8$, $d_{\rm cl}(G)\ge\tau n^2$ and $b_R(G)\le n^{5/4-\xi}$ for fixed $\tau,\xi>0$, we may choose $H$ at the start of the proof using the polynomial edit bound of Theorem~\ref{thm:next}(i), namely $d_{\rm edit}(G,H)=O_\xi(n^{2-\eta})$ for some $\eta>0$. The three parts have sizes bounded below by a positive multiple of $n$ depending only on $\tau$, so the constants in the preceding estimates are uniform. Thus $\nu=O_{\tau,\xi}(n^{-\min\{3/4+\xi,1,\eta\}})$ and \eqref{eq:rigidity-internal} yields $\norm{R-ww^T/8}{F}=O_{\tau,\xi}(n^{1-\kappa})$ for some $\kappa>0$.
\end{proof}

To verify feasibility of the template, let $H$ consist of one clique blow-up of $P_3$ and any number of clique components, and let $R_*=ww^T/8$ with $w$ as above. For a zero-sum vector $x$, write $c,a,b$ for its sums on the centre and end parts, and $d_j$ for its sum on each exterior clique. As $c+a+b+\sum_jd_j=0$, the corrected form is
\[
 x^T(A_H+I+R_*)x=(c+a+b)^2+\tfrac12(a-b)^2+\sum_jd_j^2\ge0.
\]
This is an exact feasible template, with $b_{R_*}(H)\le n/4$ for even $n$ and equality when all parts have even size.

\begin{corollary}\label{cor:balancedpath}
Let $G$ have even order $n$, and let $R\succeq0$ have diagonal at most $1/8$. Suppose that
\[
 b_R(G)=o(n^{5/4}),\qquad d_{\rm cl}(G)\ge n^2/9-o(n^2).
\]
There is a clique blow-up $B$ of $P_3$ with part sizes differing by at most one such that
\[
 d_{\rm edit}(G,B)=o(n^2),\qquad \norm{R-zz^T/8}{F}=o(n),
\]
where $z$ is $+1$ on the central part of $B$ and $-1$ on its end parts.
\end{corollary}
\begin{proof}
Take $H$ and $w$ from Theorem~\ref{thm:rigidity} and put $D=(n^2/9-d_{\rm cl}(G))_+$ and $E=d_{\rm edit}(G,H)$. Applying the proof of Theorem~\ref{thm:next}(iii) to this same $H$ gives $B$ with $d_{\rm edit}(G,B)=O(D+E)$. Since the central part retains its role, $z$ and $w$ differ on at most $O((D+E)/n)$ coordinates. Hence
\[
 \norm{R-zz^T/8}{F}
 \le \norm{R-ww^T/8}{F}+\tfrac14\sqrt n\,\norm{z-w}{2}
 =\norm{R-ww^T/8}{F}+O(\sqrt{D+E}).
\]
Both conclusions follow since $D+E=o(n^2)$ and $\norm{R-ww^T/8}{F}=o(n)$.
\end{proof}

\section{Open problems}\label{sec:open}
For a prescribed repair, Proposition~\ref{prop:witnessloss} forces a loss of at least a constant multiple of $(L-1)/n$ in some examples. What is the optimal loss rate, and how does it depend on the edit exponent?

Theorem~\ref{thm:sharp} gives a lower bound of order $nL^4$ for a fixed proportional reduction in the combined shift and repair budget. What is the optimal edit exponent when $L\le n^\gamma$ and $0<\gamma<1/4$?

\section*{Declaration on the Use of Generative AI}
The author used ChatGPT (OpenAI) to assist in discussing proof strategies and developing and checking proofs, organizing the draft, and improving the exposition.

\end{document}